\documentclass[11pt]{amsart}
\usepackage[T1]{fontenc}
\usepackage[utf8]{inputenc}
\usepackage{lmodern}
\usepackage{amsmath,amssymb,amsthm,mathtools}
\usepackage[margin=1.05in]{geometry}
\usepackage{booktabs,array,graphicx}
\usepackage{tikz}
\usetikzlibrary{arrows.meta,positioning,calc,decorations.pathreplacing,fit}
\usepackage{float}
\usepackage{enumitem}
\usepackage{upquote}
\usepackage[expansion=false]{microtype}
\usepackage{xcolor}
\usepackage[colorlinks=true,linkcolor=blue!50!black,citecolor=blue!50!black,urlcolor=blue!50!black]{hyperref}
\usepackage[capitalise,noabbrev]{cleveref}

\theoremstyle{plain}
\newtheorem{theorem}{Theorem}[section]
\newtheorem{lemma}[theorem]{Lemma}
\newtheorem{proposition}[theorem]{Proposition}
\newtheorem{corollary}[theorem]{Corollary}
\theoremstyle{definition}
\newtheorem{definition}[theorem]{Definition}
\newtheorem{example}[theorem]{Example}
\newtheorem{fact}[theorem]{Finite fact}
\theoremstyle{remark}
\newtheorem{remark}[theorem]{Remark}
\crefname{fact}{Finite fact}{Finite facts}
\Crefname{fact}{Finite fact}{Finite facts}
\crefname{appendix}{Appendix}{Appendices}
\numberwithin{equation}{section}

\newcommand{\cF}{\mathcal F}          
\newcommand{\cZ}{\mathcal Z}          
\newcommand{\cM}{\mathcal M}          
\newcommand{\cT}{\mathcal T}          
\newcommand{\cK}{\mathcal K}          
\newcommand{\cW}{\mathcal W}          
\newcommand{\cA}{\mathcal A}          
\newcommand{\nn}{\mathbb N}
\newcommand{\eps}{\varepsilon}
\newcommand{\fl}[1]{#1^{\flat}}       
\DeclareMathOperator{\Per}{Per}
\DeclareMathOperator{\Dist}{Dist}
\DeclareMathOperator{\Ret}{Ret}
\DeclareMathOperator{\Loop}{Loop}
\DeclareMathOperator{\lab}{lab}
\DeclareMathOperator{\tail}{tail}
\DeclareMathOperator{\type}{type}
\DeclareMathOperator{\nxt}{next}
\DeclareMathOperator{\prv}{prev}
\DeclareMathOperator{\val}{val}
\DeclareMathOperator{\wt}{wt}
\DeclareMathOperator{\key}{key}
\DeclareMathOperator{\src}{src}
\DeclareMathOperator{\tgt}{tgt}
\DeclareMathOperator{\loss}{loss}
\DeclareMathOperator{\Tow}{Tow}
\newcommand{\kap}{\kappa}
\newcommand{\Lmax}{\Lambda^{\max}}
\newcommand{\vin}[1]{\mathrm{in}(#1)}
\newcommand{\vout}[1]{\mathrm{out}(#1)}
\newcommand{\START}{\mathrm{START}}
\newcommand{\END}{\mathrm{END}}
\newcommand{\Arr}{\mathrm{Arr}}
\newcommand{\Dep}{\mathrm{Dep}}
\newcommand{\rp}[1]{r^{+}_{#1}}          
\newcommand{\rn}[1]{r^{-}_{#1}}          

\newcommand{\repourl}{https://github.com/Gruznov/zimin-f42}
\newcommand{\archivenote}{}
\newcommand{\lean}[1]{\nolinkurl{#1}}  
\newcommand{\kernelexport}{1d6c30ab8c94939ff1fa6410434c2cd737a41dfb3a868e761137d4a60fd749ab}
\newcommand{\leantree}{faae49fce7928ba7198740f96dca846cb65a7d8de67cc642ecc5ee870b4cd853}

\title[Binary words avoiding the fourth Zimin pattern]{Binary words avoiding the fourth Zimin pattern:\\ the exact threshold $f(4,2)=18\,615$}
\author{Mikhail Gruznov}
\AddToHook{cmd/@setauthors/after}{%
  {\centering\footnotesize Independent Researcher, Tallinn, Estonia\\
   \href{mailto:gruzerman@gmail.com}{\nolinkurl{gruzerman@gmail.com}}\par}}
\date{Version 2.5, 2026-12-04}

\begin{document}
\begin{abstract}
The Zimin patterns $Z_1=x_1$, $Z_{n+1}=Z_nx_{n+1}Z_n$ are the universal
unavoidable patterns, and $f(n,q)$ denotes the least length from which
every word over $q$ letters contains a non-erasing morphic image of $Z_n$.
This function has tower-type growth, and for the binary case of rank four
the published bounds were $10\,483\le f(4,2)\le 236\,489$. We prove
$f(4,2)=18\,615$: the longest binary words avoiding $Z_4$ have length
$18\,614$. For the upper bound we scan an avoiding word and record,
without double counting, the overlapping minimal instances of $Z_3$ that
it contains. A recurrence of an instance determines the scan between its
two occurrences, and grouping these forced stretches cuts the scan into
blocks that use pairwise disjoint sets of instances. A finite catalogue of
all possible blocks turns every avoiding word into a path of at least the
same weight in a finite graph. Two exact potential tables then exclude
paths of weight $18\,615$: each confines such a path to arcs that are
cheap for that table, and the arcs cheap for both do not reach a block
that the first table makes compulsory. The lower bound is an explicit
word. The finite steps are verified by programs in exact integer
arithmetic, without an optimisation solver. The theorem is also proved
formally in Lean~4, along the same route: the formal proof is checked by
the kernel of Lean alone, without compiled evaluation, and has been
checked again by an independently written kernel.
\end{abstract}
\maketitle
\raggedbottom

\section{Introduction}\label{sec:intro}

\subsection{Zimin patterns and the result}\label{sec:result}
The \emph{Zimin patterns} are the words over the variables $x_1,x_2,\dots$
defined by
\[
Z_1=x_1,\qquad Z_{n+1}=Z_n\,x_{n+1}\,Z_n ,
\]
so that $Z_2=x_1x_2x_1$ and $Z_3=x_1x_2x_1x_3x_1x_2x_1$. A word $w$ over
a finite alphabet \emph{contains} a pattern $p$ if some factor of $w$
equals $h(p)$ for a morphism $h$ that sends every variable to a
\emph{non-empty} word; different variables may have the same image.
Otherwise $w$ \emph{avoids} $p$. A pattern is \emph{unavoidable} if, over
every finite alphabet, all sufficiently long words contain it. By a
theorem of Zimin and, independently, of Bean, Ehrenfeucht and McNulty, a
pattern with $r$ distinct variables is unavoidable if and only if $Z_r$
contains it \cite{Zimin1982,BeanEhrenfeuchtMcNulty1979}; see also
\cite[Section~1]{RytterShur2015}.\footnote{Sections and statements of
\cite{RytterShur2015} are cited throughout by their numbers in the
preprint version, arXiv:1409.8235v1.} The patterns $Z_n$ are thus the
universal unavoidable patterns, and
\[
f(n,q)=\min\{N:\ \text{every word of length $N$ over $q$ letters contains $Z_n$}\}
\]
is the quantitative form of their unavoidability. Factors of an avoiding
word avoid, so $f(n,q)-1$ is the maximum length of a word over $q$
letters avoiding $Z_n$.

\begin{theorem}\label{thm:main}
The longest binary words avoiding $Z_4$ have length $18\,614$. Equivalently,
$f(4,2)=18\,615$.
\end{theorem}

\begin{corollary}\label{cor:patterns}
Every binary word of length $18\,615$ contains every unavoidable pattern
with at most four distinct variables.
\end{corollary}
\begin{proof}
Let $p$ be unavoidable with $r\le4$ distinct variables. By the theorem
quoted above there is a non-erasing morphism $g$ such that $g(p)$ is a
factor of $Z_r$, and $Z_r$ is a prefix of $Z_4$. A binary word $w$ of
length $18\,615$ has a factor $h(Z_4)$ with $h$ non-erasing; then
$h(g(p))$ is a factor of $w$, and $h\circ g$ is non-erasing.
\end{proof}
For $p=Z_4$ the length $18\,615$ cannot be lowered; for other patterns it
is only an upper bound for their thresholds. We do not classify the
avoiding words of length $18\,614$, and we make no statement about
$f(4,q)$ for $q\ge3$ or about $f(n,2)$ for $n\ge5$.

\subsection{Context: growth and small cases}\label{sec:context}
\emph{Growth.} For $b\ge2$ let $\Tow_b(0)=1$ and
$\Tow_b(h+1)=b^{\Tow_b(h)}$, a tower of $h$ copies of $b$. Cooper and
Rorabaugh \cite[Theorem~1.1]{CooperRorabaugh2014} proved
$f(n,q)\le\Tow_{2q+1}(n-1)$ for all $n,q\ge1$. Carayol and G\"oller
\cite[Corollary~14]{CarayolGoller2017} (see also \cite{CarayolGoller2019})
proved $f(n,2)\ge\Tow_2(n-3)$ for $n\ge4$; a binary tower-type lower
bound, of height $n-4$, was obtained independently by Conlon, Fox and
Sudakov \cite[Theorem~1.2]{ConlonFoxSudakov2019}. Hence, already over two
letters,
\[
\Tow_2(n-3)\le f(n,2)\le\Tow_5(n-1)\qquad(n\ge4).
\]
In the other regime, with $n\ge3$ fixed and $q\to\infty$, Conlon, Fox and
Sudakov \cite[Theorems~1.1 and~2.1]{ConlonFoxSudakov2019} determine the
height of the tower and its top exponent up to a lower-order term:
writing $E_q(x)=q^x$,
\[
E_q^{\circ(n-2)}\bigl(q-o(q)\bigr)\le f(n,q)\le E_q^{\circ(n-2)}(q),
\]
where the upper bound holds for all $n\ge3$ and $q\ge35$. These results
describe how fast $f$ grows; they do not determine individual values. For
$n=4$ and $q=2$ the displayed binary bounds read
$2\le f(4,2)\le5^{5^5}$.

\emph{Small cases.} Trivially $f(1,q)=1$, and $f(2,q)=2q+1$
\cite[Section~4.2]{RytterShur2015}. For $n=3$, Rytter and Shur
\cite[Section~4.2]{RytterShur2015} proved
$f(3,q)\le\sqrt e\,2^q(q+1)!+2q+1$, and Conlon, Fox and Sudakov
\cite[Theorem~1.3]{ConlonFoxSudakov2019} showed $f(3,q)=\Theta(2^qq!)$.
The value $f(3,2)=29$ was found by computer
\cite{CooperRorabaugh2014,RytterShur2015}. For $n=4$ and $q=2$,
Cooper and Rorabaugh \cite{CooperRorabaugh2014} exhibited a binary word
of length $10\,482$ avoiding $Z_4$, and Rytter and Shur
\cite[Section~4.2]{RytterShur2015} gave an upper bound, so that
\[
10\,483\le f(4,2)\le236\,489
\]
were the published bounds (they are tabulated in this form in
\cite{CarayolGoller2019}). The upper bound comes from the inequality
\begin{equation}\label{eq:RS}
f(n+1,q)\le\bigl(f(n,q)+1\bigr)\,m(n,q)+f(n,q)
\end{equation}
of \cite[Lemma~4.6]{RytterShur2015}, where $m(n,q)$ is the number of
minimal $q$-ary instances of $Z_n$ (instances none of whose proper
factors is an instance), applied with $f(3,2)=29$ and the value
$m(3,2)=7\,882$ reported there. The enumeration in OEIS
A262500 \cite{OEIS_A262500} lists $1\,751$ minimal binary instances of
$Z_3$ beginning with $0$, hence $m(3,2)=3\,502$, and our own enumeration
(\cref{fact:tree}) agrees with it. With this count, \eqref{eq:RS} gives
$f(4,2)\le105\,089$.\footnote{The value $7\,882$ also appears in
\cite[Section~2.3]{Rorabaugh2015}, where it is attributed to
\cite{RytterShur2015}. We do not know the origin of the difference. The
bound $236\,489$ remains valid, since \eqref{eq:RS} is monotone in $m$.}
\Cref{thm:main} places the exact value much closer to the lower bound.

\subsection{Idea of the proof}\label{sec:overview}
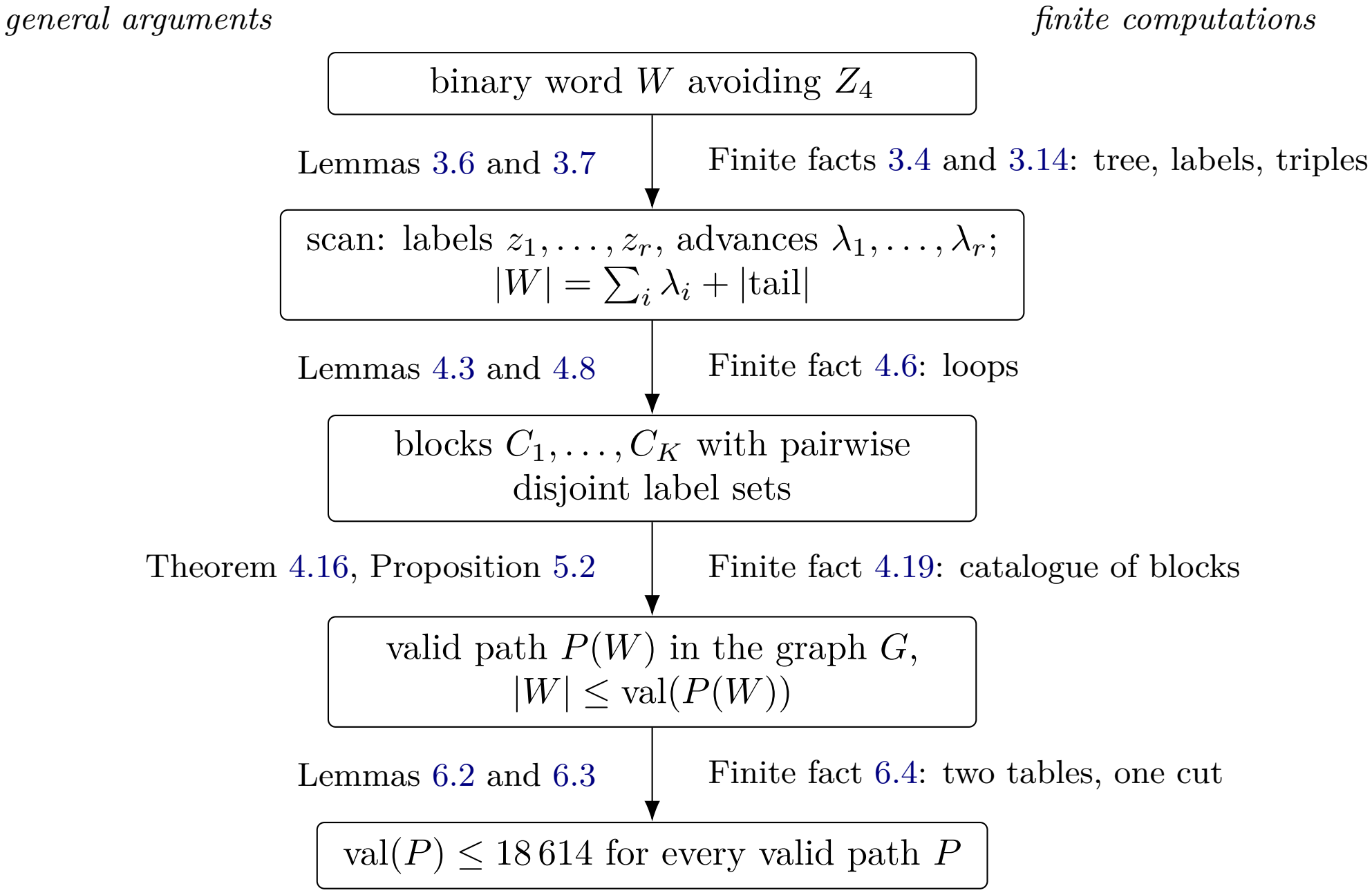
\begin{figure}[t]
\centering
\begin{tikzpicture}[
  obj/.style={draw, rounded corners=2pt, align=center, inner xsep=7pt, inner ysep=4pt,
              font=\small, minimum width=62mm},
  why/.style={font=\footnotesize, align=right, anchor=east},
  fin/.style={font=\footnotesize, align=left, anchor=west},
  node distance=9mm]
\node[obj] (w) {binary word $W$ avoiding $Z_4$};
\node[obj, below=of w] (c) {scan: labels $z_1,\dots,z_r$, advances
   $\lambda_1,\dots,\lambda_r$;\\ $|W|=\sum_i\lambda_i+|\text{tail}|$};
\node[obj, below=of c] (b) {blocks $C_1,\dots,C_K$ with pairwise\\ disjoint label sets};
\node[obj, below=of b] (p) {valid path $P(W)$ in the graph $G$,\\ $|W|\le\val(P(W))$};
\node[obj, below=of p] (v) {$\val(P)\le18\,614$ for every valid path $P$};
\draw[-{Latex[length=2mm]}] (w) -- (c);
\draw[-{Latex[length=2mm]}] (c) -- (b);
\draw[-{Latex[length=2mm]}] (b) -- (p);
\draw[-{Latex[length=2mm]}] (p) -- (v);
\node[why] at ($(w.south)!0.5!(c.north)+(-4mm,0)$) {\cref{lem:chain,lem:occ-link}};
\node[fin] at ($(w.south)!0.5!(c.north)+(4mm,0)$) {\cref{fact:tree,fact:triples}: tree, labels, triples};
\node[why] at ($(c.south)!0.5!(b.north)+(-4mm,0)$) {\cref{lem:forced,lem:disjoint}};
\node[fin] at ($(c.south)!0.5!(b.north)+(4mm,0)$) {\cref{fact:loops}: loops};
\node[why] at ($(b.south)!0.5!(p.north)+(-4mm,0)$) {\cref{thm:embedding}, \cref{prop:word-path}};
\node[fin] at ($(b.south)!0.5!(p.north)+(4mm,0)$) {\cref{fact:catalogue}: catalogue of blocks};
\node[why] at ($(p.south)!0.5!(v.north)+(-4mm,0)$) {\cref{lem:loss,lem:two-cut}};
\node[fin] at ($(p.south)!0.5!(v.north)+(4mm,0)$) {\cref{fact:certs}: two tables, one cut};
\node[font=\footnotesize\itshape, anchor=east] at ($(w.north west)+(-4mm,3mm)$) {general arguments};
\node[font=\footnotesize\itshape, anchor=west] at ($(w.north east)+(4mm,3mm)$) {finite computations};
\end{tikzpicture}
\caption{The upper bound. Each arrow is justified by the general
statements named on its left and uses the finite data named on its right.
Only the direction ``word $\Rightarrow$ path'' is needed; no path is ever
converted back into a word.}
\label{fig:pipeline}
\end{figure}

The proof of \eqref{eq:RS} cuts a long word into windows of length
$f(n,q)$ separated by single letters. Every window contains a minimal
instance of $Z_n$; if two windows contain the same one, its two
occurrences are separated by a non-empty gap and together form an instance
of $Z_{n+1}$; the pigeonhole principle finishes the argument. For $n=3$
and $q=2$ this uses one fact about recurrences---an instance of $Z_3$
cannot occur twice with a gap---but discards two kinds of information.
First, an instance \emph{can} recur without a gap, and then the letters
between the two occurrences are completely determined. Secondly,
consecutive instances overlap, and only certain instances can follow a
given one, at certain distances. Our proof keeps both, in three steps
(\cref{fig:pipeline}).

\emph{Step 1: a scan that measures length without double counting.} Read
a binary word $W$ until an instance of $Z_3$ first appears, record the
shortest such instance ending there---its \emph{label}---and restart the
reading one position after the \emph{beginning} of that label. The
restart positions advance by amounts $\lambda_1,\lambda_2,\dots$ whose
sum is $|W|$ up to a short tail, although the recorded labels overlap
heavily. The labels are exactly the $3\,502$ minimal instances of $Z_3$,
and every occurrence of a label in $W$ is recorded
(\cref{sec:scan}).

\emph{Step 2: recurrences cut the scan into independent blocks.} If $W$
avoids $Z_4$ and a label recurs, the two occurrences overlap or touch, so
the stretch of the scan between them is one of finitely many
\emph{loops}. Grouping interlocking loops yields \emph{blocks}; by
construction no label occurs in two different blocks. We enumerate, by a
small automaton, a finite \emph{catalogue} containing every block that
can arise, with an upper bound for the length it accounts for
(\cref{sec:blocks}).

\emph{Step 3: a path problem, bounded by two certificates.} Each avoiding
word now gives a path in a finite weighted graph whose arcs are catalogue
entries and transitions between them, with the side condition that the
blocks on the path use pairwise disjoint label sets; the weight of the
path is at least $|W|$ (\cref{sec:paths}). A \emph{potential table}
writes the weight of any such path as a constant minus non-negative
losses. One table gives the constant $18\,616$; a path of weight at least
$18\,615$ could then afford a loss of at most $1$, which forces it
through one particular block. A second table, with a different
distribution of losses, shows that every way of reaching that block
costs too much. Neither table alone gives a bound below $18\,616$; the
contradiction comes from intersecting the two sets of affordable arcs
(\cref{sec:upper}).

The matching lower bound is an explicit word, checked directly
(\cref{sec:lower}).

\subsection{What is proved by argument and what by computation}\label{sec:layers}
The proof has two layers, and a third layer that is \emph{not} part of
it.
\begin{enumerate}[label=(\Alph*),leftmargin=2.2em]
\item \emph{General arguments}, proved in full in this paper: the
properties of the scan, the forcing of loops, the disjointness of blocks,
the theorem that every block of an avoiding word is produced by the
automaton, the passage from words to paths, the loss identity and the
cut criterion.
\item \emph{Finite facts}, stated as numbered ``Finite facts'' and
established by exhaustive computations whose specifications are given in
\cref{app:procedures}: the tree of $Z_3$-free binary words and the labels
(\cref{fact:tree}); the data attached to labels and the transition
triples (\cref{fact:triples}); the loops (\cref{fact:loops}); the
catalogue of blocks (\cref{fact:catalogue}); the values of two integer
tables on the resulting $139\,834$ arcs and one reachability statement
(\cref{fact:certs}); and the avoidance property of one word
(\cref{fact:witness}). Each computation is finite, exact and
deterministic; where a computation is an enumeration, a general lemma
shows that the enumeration is exhaustive.
\item \emph{Searches}, by linear programming and SAT-based local search,
which produced the two tables and the word. Their correctness or
optimality is never used: a table is checked by evaluating it, and the
word by examining its factors (\cref{sec:search}).
\end{enumerate}
The argument is computer-assisted, and it is supported by two separate
verifications. The programs of an accompanying verification kit
recompute the finite facts of layer~(B) from the definitions;
\cref{sec:finite-facts} describes what they do and how far they are
independent of one another. In addition, the whole proof has been
formalized in the proof assistant Lean~4: there \cref{thm:main} is derived from the
definitions of \cref{sec:result} through formal counterparts of the
general arguments of layer~(A) and of the finite facts of layer~(B), the
latter in the form in which the proof uses them. The formal proof is
checked by the kernel of Lean and by a second kernel written
independently of it (\cref{sec:lean,sec:kernel}). The paper does not
depend on the formalization: the proofs below are complete as written,
and \cref{tab:lean,tab:lean-finite} relate the statements proved here to
the theorems of the Lean development.

\subsection*{Notation}
Words are finite sequences over $\{0,1\}$. For a word $w$ we write $|w|$
for its length, $w[i]$ for its $i$th letter ($1\le i\le|w|$) and
$w[i..j]$ for the factor from position $i$ to position $j$, which is the
empty word $\eps$ when $j<i$. If $w\ne\eps$, then $\fl w=w[2..|w|]$ is
$w$ without its first letter. A word $u$ \emph{occurs in $w$ at
position $p$} if $w[p..p+|u|-1]=u$; this occurrence \emph{starts} at $p$,
\emph{ends} at $p+|u|-1$ and \emph{occupies} the interval $[p,p+|u|-1]$.
A \emph{border} of $u$ is a non-empty word that is both a proper prefix
and a proper suffix of $u$; a border $v$ is \emph{short} if $2|v|<|u|$.
An integer $d$ with $1\le d\le|u|-1$ is a \emph{period} of $u$ if
$u[i]=u[i+d]$ for $1\le i\le|u|-d$, and $\Per(u)$ is the set of periods
of $u$. Intervals $[a,b]$ are intervals of integers, and for a statement
$S$ the bracket $[S]$ is $1$ if $S$ holds and $0$ otherwise. The main
symbols introduced later are collected in \cref{tab:notation} at the end
of \cref{sec:blocks}.

\section{Instances of Zimin patterns}\label{sec:prelim}

\begin{definition}\label{def:instance}
A word $u$ is a \emph{$Z_n$-instance} if $u=h(Z_n)$ for a morphism $h$
with $h(x_i)\ne\eps$ for $1\le i\le n$. A word \emph{contains} $Z_n$ if
one of its factors is a $Z_n$-instance, and is \emph{$Z_n$-free}
otherwise.
\end{definition}

\begin{lemma}[recursive form]\label{lem:recursive}
Let $n\ge1$. A word $u$ is a $Z_{n+1}$-instance if and only if $u=vcv$
for some $Z_n$-instance $v$ and some word $c\ne\eps$; equivalently, if
and only if $u$ has a short border that is a $Z_n$-instance. In
particular, the $Z_2$-instances are the words having a short border, the
$Z_3$-instances are the words $ABACABA$ with $A,B,C\ne\eps$, and the
shortest $Z_n$-instances have length $2^n-1$.
\end{lemma}
\begin{proof}
We have $h(Z_{n+1})=h(Z_n)\,h(x_{n+1})\,h(Z_n)$, and since $x_{n+1}$ does
not occur in $Z_n$, the word $h(x_{n+1})$ can be chosen freely among the
non-empty words, independently of $h(x_1),\dots,h(x_n)$. Finally,
$u=vcv$ with $c\ne\eps$ says precisely that $v$ is a border of $u$ with
$2|v|<|u|$. Every non-empty word is a $Z_1$-instance, which gives the
description of $Z_2$- and $Z_3$-instances.
\end{proof}

The next observation is the separation argument behind \eqref{eq:RS}; it
controls every recurrence considered later.

\begin{lemma}[window lemma]\label{lem:window}
Let $n\ge1$, let $v$ be a $Z_n$-instance and $w$ a word. If $v$ occurs in
$w$ at positions $p<p'$ with $p'-p\ge|v|+1$, then $w$ contains
$Z_{n+1}$. Consequently, if $w$ is $Z_{n+1}$-free and $v$ occurs in $w$,
with leftmost occurrence at position $s$, then every occurrence of $v$
in $w$ starts in $[s,s+|v|]$.
\end{lemma}
\begin{proof}
$w[p..p'+|v|-1]=vcv$ with $c=w[p+|v|..p'-1]$ of length
$p'-p-|v|\ge1$; apply \cref{lem:recursive}.
\end{proof}
The endpoint $s+|v|$ is allowed: two occurrences at distance exactly
$|v|$ form the square $vv$, which has no middle part.

\begin{definition}\label{def:minimal}
A $Z_n$-instance is \emph{minimal} if none of its proper factors is a
$Z_n$-instance. The set of minimal binary $Z_n$-instances is $\cM_n$.
\end{definition}

\begin{lemma}[spaced occurrences]\label{lem:spaced}
A word $w$ contains $Z_{n+1}$ if and only if some $z\in\cM_n$ occurs in
$w$ at two positions $p<p'$ with $p'-p\ge|z|+1$.
\end{lemma}
\begin{proof}
The ``if'' part is \cref{lem:window}. Conversely, let $vcv$ be a factor
of $w$, at position $a$, with $v$ a $Z_n$-instance and $c\ne\eps$. Let
$z$ be a shortest factor of $v$ that is a $Z_n$-instance, say at
position $t$ of $v$. A proper factor of $z$ that is a $Z_n$-instance
would be a shorter such factor of $v$, so $z\in\cM_n$. The word $z$
occurs in $w$ at positions $a+t-1$ and $a+t-1+|v|+|c|$, at distance
$|v|+|c|\ge|z|+1$.
\end{proof}
Thus a binary word is $Z_4$-free exactly when no element of $\cM_3$
occurs in it twice with a gap. The upper-bound proof organises the
occurrences of the elements of $\cM_3$.

\section{Labels and the scan}\label{sec:scan}

\subsection{The tree of \texorpdfstring{$Z_3$}{Z3}-free words}\label{sec:tree}

\begin{definition}[boundary words and labels]\label{def:tree}
Let $\cF$ be the set of $Z_3$-free binary words. It is closed under
taking prefixes, so it is a tree rooted at $\eps$ in which the children
of $u$ are those of $u0,u1$ that belong to $\cF$. A \emph{boundary word}
is a word $B=ux$ with $u\in\cF$, $x\in\{0,1\}$ and $B\notin\cF$. For a
boundary word $B$, its \emph{label} $\lab(B)$ is the shortest suffix of
$B$ that is a $Z_3$-instance. The set of \emph{labels} is
$\cZ=\{\lab(B):B\text{ a boundary word}\}$.
\end{definition}

\begin{lemma}\label{lem:leaf}
Let $B$ be a boundary word and write $B=y\,\lab(B)$.
\begin{enumerate}[label=\textup{(\alph*)},leftmargin=2em]
\item Every factor of $B$ that is a $Z_3$-instance is a suffix of $B$;
in particular $\lab(B)$ exists.
\item The word $B[|y|+2..|B|]=\fl{\lab(B)}$ is $Z_3$-free.
\item $\lab(B)\in\cM_3$.
\end{enumerate}
Conversely, every $z\in\cM_3$ is a boundary word with $\lab(z)=z$. Hence
$\cZ=\cM_3$.
\end{lemma}
\begin{proof}
(a) A factor of $B=ux$ that does not end at the last position is a
factor of the $Z_3$-free word $u$. (b) A factor of $\fl{\lab(B)}$ that
is a $Z_3$-instance would, by (a), be a suffix of $B$ shorter than
$\lab(B)$. (c) A proper factor of $\lab(B)$ that is a $Z_3$-instance
either ends before the last position of $B$, contradicting (a), or is a
suffix of $B$ shorter than $\lab(B)$. Conversely, let $z\in\cM_3$. All
factors of $z$ without its last letter are proper factors of $z$, so
that word is $Z_3$-free and $z$ is a boundary word; no proper suffix of
$z$ is a $Z_3$-instance, so $\lab(z)=z$.
\end{proof}

\begin{lemma}[enumeration]\label{lem:enum-tree}
For $u\in\cF$ and $x\in\{0,1\}$, the word $ux$ belongs to $\cF$ if and
only if no suffix of $ux$ is a $Z_3$-instance. Consequently a
depth-first search from $\eps$ which extends a word by a letter exactly
when the result has no suffix that is a $Z_3$-instance visits every
element of $\cF$ and meets every boundary word; if it terminates, then
$\cF$ is finite and both sets have been listed completely.
\end{lemma}
\begin{proof}
The first assertion is \cref{lem:leaf}(a) and its proof. The search
reaches $u\in\cF$ after its parent, by induction on $|u|$, and each
boundary word is met when its parent is extended.
\end{proof}
By \cref{lem:recursive}, a word of length at least $7$ is a
$Z_3$-instance if and only if it has a short border of length at least
$3$ which itself has a short border; this is the test used in the search.

\begin{fact}[the tree]\label{fact:tree}
The search of \cref{lem:enum-tree} terminates. The set $\cF$ has
$77\,381$ elements, the longest of length $28$, and there are $77\,382$
boundary words. The set $\cZ$ of labels has $3\,502$ elements, of
lengths $7$ to $25$.
\end{fact}
This recovers $f(3,2)=29$ and the count $m(3,2)=3\,502$ of
\cite{OEIS_A262500}. From now on a \emph{label} is an element of
$\cZ=\cM_3$: a concrete binary word, such as $0000000$ or $0101010$.

\subsection{The scan}\label{sec:chain}
The labels occurring in a word overlap heavily, so their lengths cannot
simply be added. The scan below charges each recorded label only for the
positions passed before the reading restarts.

\begin{definition}[scan]\label{def:chain}
Let $W$ be a binary word of length $N$. Put $p_1=1$. For $i=1,2,\dots$,
as long as $W[p_i..N]$ contains $Z_3$, let
\begin{itemize}[leftmargin=2em]
\item $e_i$ be the least index such that $W[p_i..e_i]$ contains $Z_3$,
and $B_i=W[p_i..e_i]$;
\item $z_i=\lab(B_i)$, occupying the interval $[s_i,e_i]$ of $W$, where
$s_i=e_i-|z_i|+1$;
\item $\lambda_i=s_i-p_i+1$ and $p_{i+1}=s_i+1$.
\end{itemize}
The triple $(p_i,s_i,e_i)$ is the $i$th \emph{link}, $z_i$ is its
\emph{label} and $\lambda_i$ its \emph{advance}. If $r$ is the number of
links, the \emph{tail} of $W$ is $W[p_{r+1}..N]$ (all of $W$ if $r=0$).
The sequence of links is the \emph{scan}, or \emph{chain}, of $W$.
\end{definition}
The scan is defined for every binary word; $Z_4$-freeness will be
assumed only where stated.

\begin{lemma}[basic properties of the scan]\label{lem:chain}
With the notation of \cref{def:chain}:
\begin{enumerate}[label=\textup{(\alph*)},leftmargin=2em]
\item each $B_i$ is a boundary word, $z_i\in\cZ$, $p_i\le s_i$, and
$\lambda_i=|B_i|-|z_i|+1\ge1$;
\item $s_1<s_2<\dots$ and $e_1<e_2<\dots$; in particular the scan is finite;
\item the intervals $[p_i,s_i]$, $1\le i\le r$, partition $[1,p_{r+1}-1]$,
the tail is $Z_3$-free, and
\begin{equation}\label{eq:length}
N=\sum_{i=1}^r\lambda_i+\bigl|W[p_{r+1}..N]\bigr| ;
\end{equation}
\item for $2\le i\le r$ the word $\fl{z_{i-1}}$ is a proper prefix of
$B_i$, and if $r\ge1$ the tail begins with $\fl{z_r}$.
\end{enumerate}
\end{lemma}
\begin{proof}
(a) By minimality of $e_i$ the word $W[p_i..e_i-1]$ is $Z_3$-free, so
$B_i$ is a boundary word; its label is a suffix of $B_i$, so
$s_i\ge p_i$. (b) The word $W[p_{i+1}..e_i]=W[s_i+1..e_i]=\fl{z_i}$ is
$Z_3$-free by \cref{lem:leaf}(b), so $e_{i+1}>e_i$; and
$s_{i+1}\ge p_{i+1}>s_i$. Since $e_i\le N$, the scan stops. (c) The
intervals are consecutive because $p_{i+1}=s_i+1$, and the scan stops
exactly when $W[p_{r+1}..N]$ is $Z_3$-free. (d) $B_i=W[s_{i-1}+1..e_i]$
begins with $W[s_{i-1}+1..e_{i-1}]=\fl{z_{i-1}}$, properly because
$e_{i-1}<e_i$; likewise the tail $W[s_r+1..N]$ begins with
$W[s_r+1..e_r]=\fl{z_r}$.
\end{proof}

The scan does not record a selection of the label occurrences of $W$: it
records all of them. This is what will make recurrences visible.

\begin{lemma}[every label occurrence is a link]\label{lem:occ-link}
Let $W$ be a binary word.
\begin{enumerate}[label=\textup{(\alph*)},leftmargin=2em]
\item If a label $x\in\cZ$ occurs in $W$ occupying $[a,b]$, then
$(s_m,e_m)=(a,b)$ and $z_m=x$ for some link $m$.
\item At most one occurrence of a label ends at any given position of $W$.
\item Consequently the links of $W$, in order, are exactly the
occurrences of labels in $W$ ordered by their ends, with
$p_1=1$ and $p_{i+1}=s_i+1$.
\end{enumerate}
\end{lemma}
\begin{proof}
(a) The tail is $Z_3$-free, so $a<p_{r+1}$, and by \cref{lem:chain}(c)
there is a unique $m$ with $a\in[p_m,s_m]$. The word $W[p_m..b]$ contains
$x$, so $e_m\le b$. If $e_m<b$, then $z_m$, which occupies $[s_m,e_m]$
with $a\le s_m$ and $e_m<b$, would be a proper factor of $x$ that is a
$Z_3$-instance, contradicting the minimality of $x$. Hence $e_m=b$. Now
$x$ and $z_m$ are both suffixes of $B_m$ that are $Z_3$-instances; $z_m$
is the shortest such suffix and $x$ has no proper suffix that is a
$Z_3$-instance, so $x=z_m$ and $a=s_m$.
(b) Of two label occurrences with the same end, one is a suffix of the
other; both are minimal, so they coincide.
(c) Each link is an occurrence of its label, and conversely by (a); the
order is that of \cref{lem:chain}(b).
\end{proof}

\begin{lemma}[restart property]\label{lem:restart}
Let $0\le i<j\le r$ and $\delta=p_{i+1}-1$. The scan of the word
$V=W[p_{i+1}..e_j]$, taken on its own, begins with the $j-i$ links
$(p_k-\delta,\ s_k-\delta,\ e_k-\delta)$, $k=i+1,\dots,j$, with the same
labels and advances as links $i+1,\dots,j$ of $W$.
\end{lemma}
\begin{proof}
By induction on $k$. Suppose the links of $V$ before the $(k-i)$th are
the shifted links $i+1,\dots,k-1$ of $W$ (nothing is assumed for
$k=i+1$). Then the next restart position of $V$ is $p_k-\delta$. Since
$e_k\le e_j$, the factor $W[p_k..e_k]$ lies inside $V$ and contains $Z_3$,
while $W[p_k..e]$ is $Z_3$-free for $p_k\le e<e_k$. So the next link of
$V$ exists, ends at $e_k-\delta$, and has the same boundary word $B_k$,
hence the same label and start.
\end{proof}

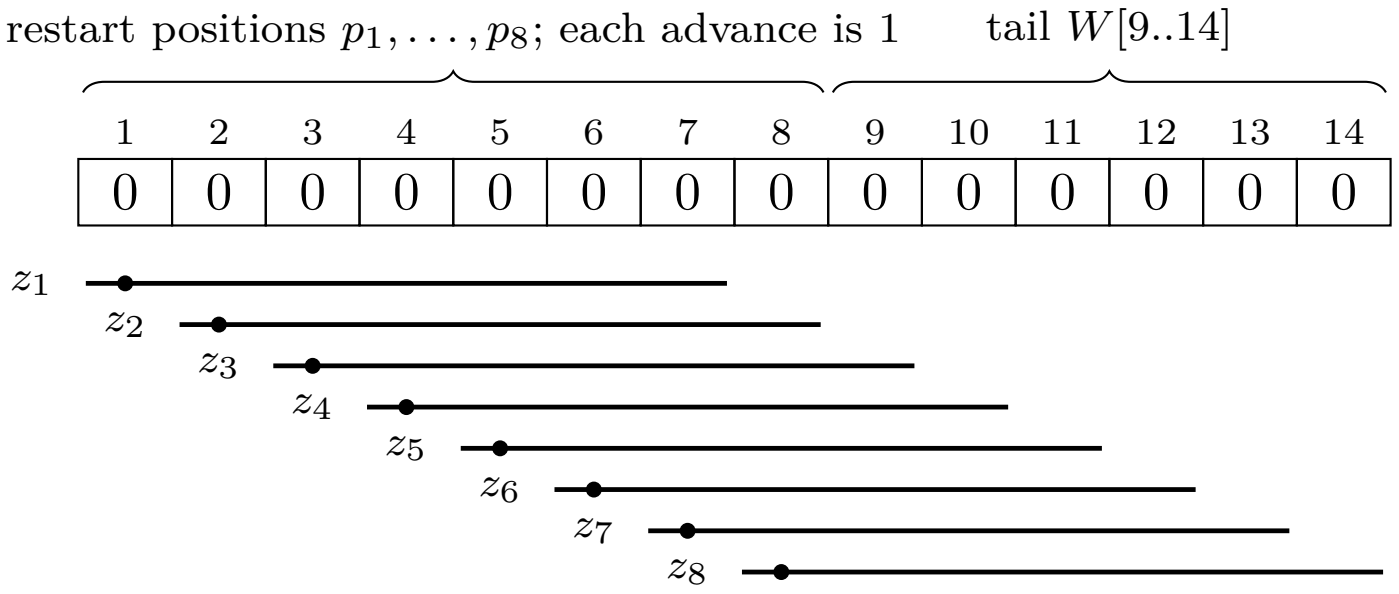
\begin{figure}[ht]
\centering
\begin{tikzpicture}[x=6.2mm,y=4.4mm]
\foreach \i in {1,...,14} {
  \draw (\i-1,0) rectangle (\i,1);
  \node at (\i-0.5,0.5) {\small $0$};
  \node[font=\tiny] at (\i-0.5,1.4) {\i};
}
\foreach \i in {1,...,8} {
  \draw[line width=0.9pt] (\i-0.92,-0.25-0.62*\i) -- (\i+5.92,-0.25-0.62*\i);
  \fill (\i-0.5,-0.25-0.62*\i) circle (1.5pt);
  \node[font=\scriptsize,anchor=east] at (\i-1.05,-0.25-0.62*\i) {$z_{\i}$};
}
\draw[decorate,decoration={brace,amplitude=4pt}] (0.05,2.0) -- (7.95,2.0)
   node[midway,above=4pt,font=\scriptsize]{restart positions $p_1,\dots,p_8$; each advance is $1$};
\draw[decorate,decoration={brace,amplitude=4pt}] (8.05,2.0) -- (13.95,2.0)
   node[midway,above=4pt,font=\scriptsize]{tail $W[9..14]$};
\end{tikzpicture}
\caption{The scan of $0^{14}$. The bars are the eight recorded
occurrences of the label $0^7$; the dot on bar $z_i$ marks
$p_i=s_i=i$. Positions $9$--$14$ form the tail although they are covered
by recorded occurrences.}
\label{fig:chain}
\end{figure}

\begin{example}[advances are not instance lengths]\label{ex:unary}
Let $W=0^{14}$. The first $Z_3$-instance met by the scan is $0^7=W[1..7]$ (it
is $ABACABA$ with $A=B=C=0$, and shorter words are $Z_3$-free), so the
first link is $(1,1,7)$ and the scan restarts at position $2$. In the
same way link $i$ is $(i,i,i+6)$ for $1\le i\le8$: eight links, all with
label $0^7$ and advance $1$, and the tail $W[9..14]=0^6$. Identity
\eqref{eq:length} reads $14=8\cdot1+6$. The eight recorded occurrences
overlap (\cref{fig:chain}); the word is $Z_4$-free because $14<15$.
\end{example}

\subsection{Data attached to labels}\label{sec:data}
Three numbers attached to a label bound the first advance, the tail and
the number of recurrences; a finite set of triples describes the possible
consecutive pairs of links.

\begin{definition}\label{def:weights}
For $z\in\cZ$ let
\begin{align*}
g(z)&=\max\{\,|B|-|z|+1:\ B\text{ a boundary word with }\lab(B)=z\,\},\\
\tail(z)&=\max\{\,|u|:\ u\in\cF\text{ and }\fl z\text{ is a prefix of }u\,\},
\end{align*}
and let the \emph{capacity} $\kap(z)$ be the largest size of a set
$D\subseteq\{0,1,\dots,|z|\}$ with $0\in D$ such that $|a-b|\in\Per(z)\cup\{|z|\}$
for all distinct $a,b\in D$.
\end{definition}
Here $\tail(z)$ is well defined because $\fl z$ is a proper factor of the
minimal instance $z$, hence belongs to $\cF$.

\begin{lemma}\label{lem:cap}
Let $W$ be a binary word with $r\ge1$ links.
\begin{enumerate}[label=\textup{(\alph*)},leftmargin=2em]
\item $\lambda_1\le g(z_1)$, and the tail of $W$ has length at most $\tail(z_r)$.
\item If $W$ is $Z_4$-free and links $i<j$ have the same label $z$, then
$1\le s_j-s_i\le|z|$ and $s_j-s_i\in\Per(z)\cup\{|z|\}$. Moreover, at
most $\kap(z)$ links of $W$ have label $z$.
\end{enumerate}
\end{lemma}
\begin{proof}
(a) $B_1$ is a boundary word with label $z_1$ and
$\lambda_1=|B_1|-|z_1|+1$ (\cref{lem:chain}(a)). The tail is a
$Z_3$-free word with prefix $\fl{z_r}$ (\cref{lem:chain}(c),(d)).
(b) By the window lemma all occurrences of $z$ start in an interval
$[s,s+|z|]$, so $\Delta=s_j-s_i\le|z|$. If $\Delta<|z|$, the two
occurrences overlap in $|z|-\Delta$ positions, which gives
$z[k]=z[k+\Delta]$ for $1\le k\le|z|-\Delta$, that is,
$\Delta\in\Per(z)$. Hence the starts of the links labelled $z$, measured
from the first of them, form a set $D$ as in \cref{def:weights}.
\end{proof}

\begin{definition}[transition triples]\label{def:triples}
A \emph{transition triple} is a triple $(y,z,\lambda)$ with $y,z\in\cZ$
and $\lambda\in\nn$ for which there is a boundary word $B$ such that
\[
\lab(B)=z,\qquad |B|-|z|+1=\lambda,\qquad \fl y\text{ is a proper prefix of }B .
\]
The set of transition triples is $\cT$; we write $\src(y,z,\lambda)=y$
and $\tgt(y,z,\lambda)=z$, and say that the triple \emph{leads to} $z$.
For a word with $r$ links and $2\le m\le r$, the \emph{triple of link
$m$} is $\tau_m=(z_{m-1},z_m,\lambda_m)$.
\end{definition}

\begin{lemma}\label{lem:triples}
$\tau_m\in\cT$ for $2\le m\le r$.
\end{lemma}
\begin{proof}
Take $B=B_m$ and use \cref{lem:chain}(a),(d).
\end{proof}

\begin{fact}[label data and triples]\label{fact:triples}
The capacity $\kap(z)$ equals $8$ for the two labels $0^7$ and $1^7$,
equals $4$ for eight labels, among them $0101010$ and $1010101$, and
equals $2$ for the remaining $3\,492$ labels. The maximum of $g$ is
$22$. There are $|\cT|=77\,016$ transition triples.
\end{fact}
The eight labels of capacity $4$ are $0101010$, $010010010$,
$0110110110$, $011001100110$ and their complements.
The set $\cT$ is obtained from the boundary words: for a boundary word
$B$ and a proper prefix $B[1..k]$ with $k\ge6$, every label $y$ with
$\fl y=B[1..k]$ contributes $(y,\lab(B),|B|-|\lab(B)|+1)$. The capacity
$8$ is attained in \cref{ex:unary}.

\section{Recurrences, blocks and the catalogue}\label{sec:blocks}
In a $Z_4$-free word a label can recur only at distance at most its
length. We show that such a recurrence determines the scan between the
two occurrences (\cref{sec:loops}), group interlocking recurrences into
blocks (\cref{sec:blockdef}), and enumerate a finite set of abstract
objects which contains the image of every block
(\cref{sec:queues,sec:automaton,sec:embedding}).

\subsection{What a recurrence forces}\label{sec:loops}

\begin{definition}[loop words and loops]\label{def:loop}
For $z\in\cZ$ let $\Dist(z)=\Per(z)\cup\{|z|\}$. For $d\in\Dist(z)$ the
\emph{loop word} is
\[
Y_d(z)=z[1..d]\,z ,
\]
a word of length $d+|z|$ in which $z$ occurs at positions $1$ and $d+1$
(at position $1$ because $d$ is a period of $z$ or $d=|z|$). Consider the
scan of the word $\fl{Y_d(z)}$, and report its positions in the
coordinates of $Y_d(z)$, so that it starts at position $2$. By
\cref{lem:loop-basic}(b) below, one of its links occupies
$[d+1,d+|z|]$. Let $y_1,\dots,y_k$ and $\lambda'_1,\dots,\lambda'_k$ be
the labels and advances of its links up to and including that one. The
\emph{loop} of $z$ at distance $d$ is the sequence of triples
\[
\Loop(z,d)=\bigl((z,y_1,\lambda'_1),\,(y_1,y_2,\lambda'_2),\,\dots,\,(y_{k-1},y_k,\lambda'_k)\bigr).
\]
\end{definition}

\begin{lemma}[loop words]\label{lem:loop-basic}
Let $z\in\cZ$, $d\in\Dist(z)$ and $Y=Y_d(z)$.
\begin{enumerate}[label=\textup{(\alph*)},leftmargin=2em]
\item $Y$ is $Z_4$-free.
\item The scan of $\fl Y$ has a link occupying $[d+1,d+|z|]$, with label
$z$; so $\Loop(z,d)$ is well defined, and its last triple leads to $z$.
\item Every triple of $\Loop(z,d)$ belongs to $\cT$; the first has
source $z$; the target of each triple is the source of the next; and
the advances of its triples sum to $d$.
\end{enumerate}
\end{lemma}
\begin{proof}
(a) Since $d\le|z|$, the two occurrences of $z$ at positions $1$ and
$d+1$ cover $Y$. Let a label $x$ occur in $Y$ occupying $[a,b]$. If
$[a,b]$ lies inside one of these two occurrences, then $x$ is a factor
of the minimal instance $z$ that is a $Z_3$-instance, so $x=z$ and
$[a,b]$ is that occurrence. Otherwise $a\le d$ and $b\ge|z|+1$. Hence
every occurrence of a label $x\ne z$ contains position $d$, so two such
occurrences of the same $x$ overlap and their starts differ by less than
$|x|$; and every occurrence of $z$ starts in $[1,d+1]$, so two of them
are at distance at most $d\le|z|$. By \cref{lem:spaced}, $Y$ is
$Z_4$-free.
(b) The label $z$ occurs in the word $\fl Y$, occupying $[d+1,d+|z|]$ in
the coordinates of $Y$; apply \cref{lem:occ-link}(a) to $\fl Y$.
(c) The first link of $\fl Y$ has a boundary word $B$ that begins at
position $2$ of $Y$. Since $Y[2..|z|]=\fl z$ is $Z_3$-free, $B$ is
longer than $\fl z$, so $\fl z$ is a proper prefix of $B$ and
$(z,y_1,\lambda'_1)\in\cT$. The later triples are triples of links of
$\fl Y$ and belong to $\cT$ by \cref{lem:triples}. The chaining holds by
construction. Finally the restart position moves from $2$ to $d+2$ in
the course of these $k$ links, and each link moves it by its advance.
\end{proof}

\begin{lemma}[forced loop]\label{lem:forced}
Let $W$ be $Z_4$-free and let links $i<j$ have the same label $z$. Put
$d=s_j-s_i$. Then $d\in\Dist(z)$, $W[s_i..e_j]=Y_d(z)$, and
\[
(\tau_{i+1},\tau_{i+2},\dots,\tau_j)=\Loop(z,d).
\]
\end{lemma}
\begin{proof}
By \cref{lem:cap}(b), $d\in\Dist(z)$ and $d\le|z|$, so the two
occurrences of $z$ cover $[s_i,e_j]$ and $W[s_i..e_j]=z[1..d]\,z$. By the
restart property (\cref{lem:restart}), the scan of
$W[p_{i+1}..e_j]=W[s_i+1..e_j]=\fl{Y_d(z)}$ begins with the shifted links
$i+1,\dots,j$ of $W$. In the coordinates of $Y_d(z)$, link $j$ occupies
$[d+1,d+|z|]$; it is therefore the link of \cref{lem:loop-basic}(b),
since distinct links have distinct starts. The labels and advances of
links $i+1,\dots,j$, together with the label $z=z_i$ preceding them, are
by definition the triples $\tau_{i+1},\dots,\tau_j$.
\end{proof}

Two occurrences of $z$ that are \emph{consecutive} occurrences of $z$
give a loop that does not visit $z$ on the way:

\begin{definition}[first-return distances]\label{def:ret}
For $z\in\cZ$ let
\[
\Ret(z)=\{\,d\in\Dist(z):\ \text{no triple of $\Loop(z,d)$ other than the last leads to }z\,\}.
\]
\end{definition}
\begin{remark}\label{rem:ret}
By \cref{lem:occ-link}, a triple of $\Loop(z,d)$ other than the last
leads to $z$ exactly when $z$ occurs in $Y_d(z)$ at a position strictly
between $1$ and $d+1$. Comparing overlaps, this happens if and only if
$d=d_1+d_2$ with $d_1,d_2\in\Per(z)$. So $\Ret(z)$ consists of the
elements of $\Dist(z)$ that are not sums of two periods of $z$; for
instance $\Ret(0^7)=\{1\}$ and $\Ret(0101010)=\{2,7\}$. This description
is not used below.
\end{remark}

\begin{fact}[loops]\label{fact:loops}
There are $\sum_{z\in\cZ}|\Dist(z)|=11\,366$ pairs $(z,d)$ with
$d\in\Dist(z)$, and $\sum_{z\in\cZ}|\Ret(z)|=11\,338$ of them have
$d\in\Ret(z)$. The loops $\Loop(z,d)$ for these pairs are computed as in
\cref{def:loop}.
\end{fact}

\subsection{Blocks}\label{sec:blockdef}
\emph{From now on $W$ is a $Z_4$-free binary word with $r\ge1$ links.}
For a link $i$ put
\[
\nxt(i)=\min\{j>i:\ z_j=z_i\},\qquad \prv(i)=\max\{j<i:\ z_j=z_i\},
\]
when these sets are non-empty. Link $i$ is \emph{open} if $\nxt(i)$
exists and \emph{final} otherwise. For an open link $i$ let
$d_i=s_{\nxt(i)}-s_i$; by \cref{lem:forced} and the definition of $\nxt$,
\begin{equation}\label{eq:open}
d_i\in\Ret(z_i)\qquad\text{and}\qquad(\tau_{i+1},\dots,\tau_{\nxt(i)})=\Loop(z_i,d_i).
\end{equation}

\begin{definition}[cut points and blocks]\label{def:J}
For $0\le m\le r$ let
\[
J(m)=\max\bigl(\{m\}\cup\{\nxt(i):\ i\le m,\ i\text{ open}\}\bigr).
\]
An index $m$ is a \emph{cut point} if $J(m)=m$. If
$0=c_0<c_1<\dots<c_K=r$ are the cut points, the \emph{blocks} of $W$ are
the sets of links $C_i=\{c_{i-1}+1,\dots,c_i\}$, $1\le i\le K$.
\end{definition}
The function $J$ is non-decreasing with $J(m)\ge m$, $J(0)=0$ and
$J(r)=r$, so $0$ and $r$ are cut points and the blocks partition
$\{1,\dots,r\}$. By \eqref{eq:open}, $J(m)$ is the last link whose
triple is already determined by the recurrences that started at or
before $m$: every $k$ with $m<k\le J(m)$ lies in the range
$i<k\le\nxt(i)$ of some open link $i\le m$.

\begin{lemma}[labels of different blocks are disjoint]\label{lem:disjoint}
\begin{enumerate}[label=\textup{(\alph*)},leftmargin=2em]
\item If $i$ is open, no $m$ with $i\le m<\nxt(i)$ is a cut point.
\item All links with a given label lie in one block.
\item The first link of a block is the first link with its label.
\end{enumerate}
\end{lemma}
\begin{proof}
(a) For such $m$, $J(m)\ge\nxt(i)>m$. (b) Consecutive links with the same
label are $i$ and $\nxt(i)$, and by (a) no cut point separates them.
(c) If $m$ is the first link of its block and $\prv(m)$ existed, it would
lie in the same block by (b), hence not before $m$.
\end{proof}

\begin{figure}[ht]
\centering
\begin{tikzpicture}[x=13mm,y=10mm]
\foreach \i/\l in {1/a,2/b,3/a,4/b,5/a,6/b,7/a,8/b} {
  \node[draw,circle,inner sep=1.5pt,minimum size=6.5mm,font=\small] (n\i) at (\i,0) {$\l$};
  \node[font=\scriptsize] at (\i,-0.62) {\i};
}
\foreach \i/\j in {1/3,3/5,5/7} {\draw[-{Latex[length=1.6mm]}] (n\i) to[bend left=42] (n\j);}
\foreach \i/\j in {2/4,4/6,6/8} {\draw[-{Latex[length=1.6mm]},densely dashed] (n\i) to[bend left=42] (n\j);}
\node[font=\scriptsize,anchor=east] at (0.3,-0.62) {link $m$};
\node[font=\scriptsize,anchor=east] at (0.3,-1.12) {$J(m)$};
\foreach \i/\v in {1/3,2/4,3/5,4/6,5/7,6/8,7/8,8/8} {\node[font=\scriptsize] at (\i,-1.12) {\v};}
\draw[thick] (8.5,-1.35) -- (8.5,0.9);
\draw[thick] (0.42,-1.35) -- (0.42,0.9);
\end{tikzpicture}
\caption{The block of $(01)^7$. An arrow joins each open link $i$ to
$\nxt(i)$ (solid for the label $a$, dashed for $b$). Every position
between two links is spanned by an arrow, so the only cut points are $0$
and $8$ (vertical bars).}
\label{fig:block}
\end{figure}
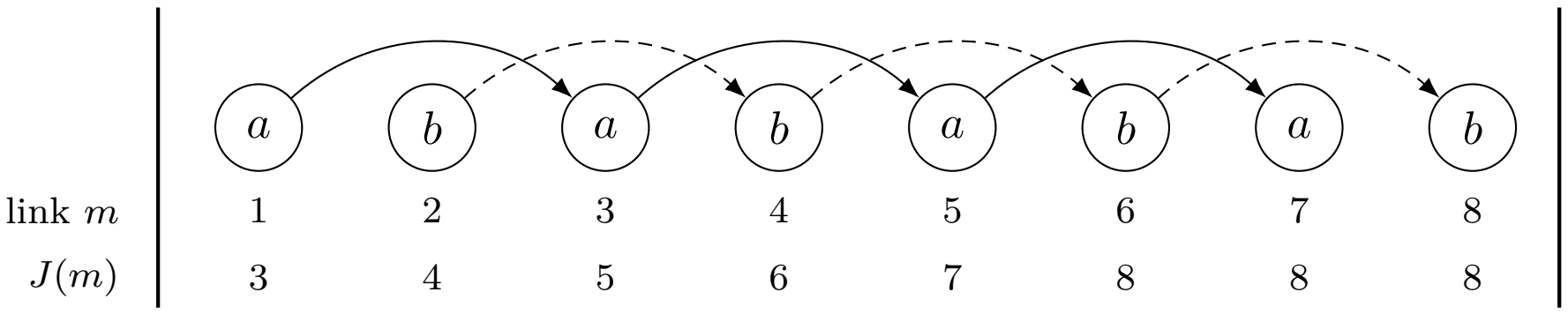

\begin{example}[interlocking recurrences]\label{ex:alternating}
Let $W=(01)^7$, $a=0101010$ and $b=1010101$. The scan has eight links
$(i,i,i+6)$, $1\le i\le8$, with labels $a,b,a,b,a,b,a,b$ and advances
$1$; the tail is $W[9..14]$. Here $\nxt(i)=i+2$ for $i\le6$, with
$d_i=2$, and links $7$ and $8$ are final. Hence
\[
(J(1),\dots,J(8))=(3,4,5,6,7,8,8,8),
\]
and the only cut points are $0$ and $8$: the recurrences of $a$ and of
$b$ interlock, and all eight links form one block (\cref{fig:block}).
Its label set is $\{a,b\}$, and the advances of links $2,\dots,8$ sum to
$7$. Each of the two labels occurs four times, which is its capacity.
\end{example}

\subsection{The queues of a word}\label{sec:queues}
We now describe a block by local data that can be enumerated without
knowing the word. At a link $m$, the triples
$\tau_{m+1},\dots,\tau_{J(m)}$ are already determined by recurrences
begun at or before $m$; we call this sequence a \emph{queue}. A flag on
each queued triple records whether the link it leads to is the announced
return of a label already met.

\begin{definition}[queues of a word]\label{def:queues}
For $1\le m\le r$ the \emph{arrival queue} and the \emph{departure queue}
of link $m$ are the sequences of flagged triples
\begin{align*}
\rho_m&=\bigl(\tau_k\bigr)_{m<k\le J(m-1)}
  &&\text{with $\tau_k$ flagged by }[\prv(k)\text{ exists and }\prv(k)\le m-1],\\
\sigma_m&=\bigl(\tau_k\bigr)_{m<k\le J(m)}
  &&\text{with $\tau_k$ flagged by }[\prv(k)\text{ exists and }\prv(k)\le m].
\end{align*}
The \emph{arrival flag} of link $m$ is $f_m=[\prv(m)\text{ exists}]$.
Below we abbreviate ``$\prv(k)$ exists and $\prv(k)\le m$'' to
$\prv(k)\le m$.
\end{definition}
The arrival queue is what the links before $m$ have determined about the
links after $m$; the departure queue also takes into account the
recurrence, if any, that starts at $m$ itself. Three simple remarks:
\begin{itemize}[leftmargin=2em]
\item $\sigma_m$ is empty exactly when $m$ is a cut point.
\item For $k>m$, the condition $\prv(k)\le m$ says that $k=\nxt(i)$ for
some link $i\le m$: the flag of $\tau_k$ in $\sigma_m$ is $1$ exactly when
link $k$ is the next occurrence of the label of some link among
$1,\dots,m$. In particular $\prv(k)=m$ if and only if $k=\nxt(m)$.
\item If $\prv(k)=i\le m$ for some $k>m$, then $i$ is open with
$\nxt(i)=k$, so $k\le J(m)$: the triple of every such link $k$ is in
$\sigma_m$.
\end{itemize}
The queues are defined from the whole word. They do not assert that a
left-to-right reading could predict a future recurrence; they only
record it.

In \cref{ex:alternating} all advances are $1$; writing $x^{\varphi}$ for
a triple leading to the label $x$ with flag $\varphi$, the queues are as
follows.
\begin{center}
\begin{tabular}{@{}ccclll@{}}
\toprule
link $m$ & label & $f_m$ & arrival queue $\rho_m$ & role & departure queue $\sigma_m$\\
\midrule
$1$ & $a$ & $0$ & $()$ & open, $d=2$ & $(b^0,a^1)$\\
$2$ & $b$ & $0$ & $(a^1)$ & open, $d=2$ & $(a^1,b^1)$\\
$3$ & $a$ & $1$ & $(b^1)$ & open, $d=2$ & $(b^1,a^1)$\\
$4$ & $b$ & $1$ & $(a^1)$ & open, $d=2$ & $(a^1,b^1)$\\
$5$ & $a$ & $1$ & $(b^1)$ & open, $d=2$ & $(b^1,a^1)$\\
$6$ & $b$ & $1$ & $(a^1)$ & open, $d=2$ & $(a^1,b^1)$\\
$7$ & $a$ & $1$ & $(b^1)$ & final & $(b^1)$\\
$8$ & $b$ & $1$ & $()$ & final & $()$\\
\bottomrule
\end{tabular}
\end{center}
Here $\Loop(a,2)=((a,b,1),(b,a,1))$ and $\Loop(b,2)=((b,a,1),(a,b,1))$.
At link $1$ the recurrence of $a$ at distance $2$ announces the two
triples of $\Loop(a,2)$; the second leads back to $a$ and is flagged. At link $2$ the announcement ``$a$ next'' is still
pending and the recurrence of $b$ adds a triple behind it. At link $7$
no further $a$ is announced, but the pending return to $b$ remains. Only
at link $8$ is the departure queue empty.

\subsection{The pending-loop automaton}\label{sec:automaton}
The passage from $\rho_m$ to $\sigma_m$, and from $\sigma_m$ to
$\rho_{m+1}$, obeys local rules. We collect rules of this kind into an
automaton and enumerate its runs.

\begin{definition}[abstract queues]\label{def:abstract-queue}
A \emph{queue} is a finite sequence
$\rho=((\tau_1,\varphi_1),\dots,(\tau_k,\varphi_k))$ of \emph{flagged
triples} $(\tau_i,\varphi_i)\in\cT\times\{0,1\}$ such that
$\tgt(\tau_i)=\src(\tau_{i+1})$ for $1\le i<k$; its \emph{source} is
$\src(\tau_1)$ and its length is $|\rho|=k$. Two queues \emph{agree} if
their sequences of triples coincide on the first $\min(|\rho|,|\rho'|)$
positions. The \emph{merge} $\rho\sqcup\rho'$ of two agreeing queues is
the longer of the two sequences of triples, with the flag at each
position equal to the maximum of the flags that $\rho$ and $\rho'$ have
at that position. For $z\in\cZ$ and $d\in\Ret(z)$, the queue
$\overline{\Loop}(z,d)$ is $\Loop(z,d)$ with flag $1$ on its last triple
and flag $0$ on the others.
\end{definition}

\begin{definition}[automaton]\label{def:automaton}
The \emph{states} are the \emph{arrival states} $\Arr(z;\rho;f)$ and the
\emph{departure states} $\Dep(z;\sigma)$, where $z\in\cZ$, $f\in\{0,1\}$
and $\rho,\sigma$ are queues that are empty or have source $z$. The
\emph{transitions} are:
\begin{description}[leftmargin=1.5em,style=nextline]
\item[Final role] $\Arr(z;\rho;f)\to\Dep(z;\rho)$, allowed if no triple
of $\rho$ leads to $z$.
\item[Open role with distance $d\in\Ret(z)$]
$\Arr(z;\rho;f)\to\Dep\bigl(z;\rho\sqcup\overline{\Loop}(z,d)\bigr)$,
allowed if
\begin{enumerate}[label=\textup{(R\arabic*)},leftmargin=3em]
\item no triple of $\rho$ with flag $1$ leads to $z$;
\item $\rho$ and $\overline{\Loop}(z,d)$ agree;
\item if some triple of $\rho$ leads to $z$, the first such triple is at
position $|\Loop(z,d)|$ of $\rho$;
\item it is not the case that $f=1$ and $\kap(z)=2$.
\end{enumerate}
\item[Forced transition] $\Dep(z;\sigma)\to\Arr(y;\sigma';\varphi)$ of
\emph{weight} $\lambda$, if $\sigma$ is non-empty with first element
$((z,y,\lambda),\varphi)$ and remainder $\sigma'$.
\end{description}
A state $\Dep(z;())$ is \emph{terminal}.
\end{definition}
A non-terminal departure state has exactly one outgoing transition; an
arrival state may have several, one for each allowed role.

\begin{definition}[block walks]\label{def:walk}
A \emph{block walk} with \emph{entry label} $x$ is a finite sequence of
transitions
\[
\Arr(x;();0)=\Arr_1\to\Dep_1\to\Arr_2\to\Dep_2\to\dots\to\Arr_n\to\Dep_n ,
\]
in which every $\Arr_i\to\Dep_i$ is a role, every $\Dep_i\to\Arr_{i+1}$
is a forced transition, $\Dep_n$ is terminal and no earlier $\Dep_i$ is
terminal, and which satisfies the following conditions for every label
$u$. Write $\Arr_i=\Arr(w_i;\rho_i;f_i)$.
\begin{enumerate}[label=\textup{(W\arabic*)},leftmargin=3em]
\item The first $i$ with $w_i=u$ has $f_i=0$, and every later one has $f_i=1$.
\item At most $\kap(u)$ indices $i$ have $w_i=u$.
\item At most one index $i$ with $w_i=u$ has the final role.
\item At most $\kap(u)-1$ indices $i$ with $w_i=u$ have an open role.
\item The distances of the open roles at the indices $i$ with $w_i=u$
sum to at most $|u|$.
\end{enumerate}
The walk has \emph{length} $n$, \emph{exit label} $w_n$, \emph{label set}
$\{w_1,\dots,w_n\}$, \emph{key}
$(x,\,w_n,\,\{w_1,\dots,w_n\})$, and \emph{internal advance} $\Lambda$,
the sum of the weights of its $n-1$ forced transitions.
\end{definition}

Three comments may prevent misreadings.

\emph{Soundness is all that is needed.} The catalogue defined below
consists of the keys of all block walks, each with the largest internal
advance among the walks having that key. Admitting additional walks can
only add keys or raise these maxima, which weakens the final upper bound
but cannot invalidate it. Conversely, every restriction built into
\cref{def:automaton,def:walk} must be shown to hold for the blocks of
$Z_4$-free words; this is the content of \cref{thm:embedding}, and it is
the only property of the automaton that the proof uses. We do \emph{not}
claim that every block walk comes from a word. The particular rules
(R1)--(R4) and (W1)--(W5) were chosen because they are local, easy to
enumerate, and strong enough for the final bound.

\emph{Walks are sequences, not simple paths.} A state may occur several
times in a walk: in the walk of $0^{14}$ (\cref{ex:walks}) the state
$\Arr(0^7;();1)$ occurs seven times. Conditions (W1)--(W5) depend on the
whole sequence, so an enumeration of block walks must not identify
partial walks ending in the same state.

\emph{Some conditions are redundant.} When $\kap(u)=2$, (W5) follows from
(W4), since every distance in $\Ret(u)$ is at most $|u|$; and in a walk
that reaches a terminal state, (W4) follows from (W2), because the last
role taken at any label must be final (an open role puts a return to its
label into the queue, and the walk cannot end before the queue is
empty). They are listed because they are tested on partial walks, where
they prune the enumeration.

\begin{example}[two walks]\label{ex:walks}
(1) For the word of \cref{ex:alternating}, the table in
\cref{sec:queues} is a block walk: its row $m$ shows the arrival state
$\Arr_m=\Arr(z_m;\rho_m;f_m)$, the role taken, and the departure state
$\Dep_m=\Dep(z_m;\sigma_m)$. For instance, at $m=2$ the queue
$\rho_2=(a^1)$ and $\overline{\Loop}(b,2)=(a^0,b^1)$ agree and merge to
$(a^1,b^1)$; and at $m=7$ the final role is allowed because $\rho_7=(b^1)$
has no triple leading to $a$. The walk has key $(a,b,\{a,b\})$ and
internal advance $7$; the state $\Arr(a;(b^1);1)$ occurs three times.

(2) Let $z=0^7$. Then $\Ret(z)=\{1\}$ and $\Loop(z,1)=((z,z,1))$. The
block of $0^{14}$ (\cref{ex:unary}) is the walk in which the roles at
$\Arr_1,\dots,\Arr_7$ are open with $d=1$ and the role at $\Arr_8$ is
final; each departure queue $\sigma_m$, $m\le7$, is $(z^1)$. Its key is
$(z,z,\{z\})$ and its internal advance is $7$. Conditions (W2), (W4) and
(W5) all hold with equality: $8=\kap(z)$ arrivals, $7$ open roles, total
distance $7=|z|$. No block walk with this key has a larger internal
advance, since it has at most eight arrivals, joined by forced
transitions of weight $1$.
\end{example}

\begin{lemma}[enumeration of block walks]\label{lem:finite-walks}
Every block walk has length at most $\sum_{u\in\cZ}\kap(u)=7\,032$, and
there are finitely many block walks. They are all produced by the
depth-first search which, starting from each $\Arr(x;();0)$, $x\in\cZ$,
follows every allowed role and then the forced transition, abandons a
partial walk as soon as one of \textup{(W1)--(W5)} fails for it, and
records a walk whenever a terminal state is reached.
\end{lemma}
\begin{proof}
(W2) bounds the number of arrivals at each label, and
$\sum_u\kap(u)=2\cdot8+8\cdot4+3\,492\cdot2$ by \cref{fact:triples}. An
arrival state has at most $1+|\Ret(z)|$ outgoing roles and a departure
state at most one transition, so the search tree is finite. Each of
(W1)--(W5), once violated by an initial part of a sequence, is violated
by every extension of it; so abandoning violating partial walks loses no
block walk, and every block walk is reached through its own initial
parts.
\end{proof}

\subsection{Blocks are block walks}\label{sec:embedding}

\begin{theorem}[block embedding]\label{thm:embedding}
Let $W$ be a $Z_4$-free binary word with $r\ge1$ links, and let
$C=\{c+1,\dots,c'\}$ be one of its blocks. For $m\in C$ let
\[
\Arr_m=\Arr(z_m;\rho_m;f_m),\qquad \Dep_m=\Dep(z_m;\sigma_m),
\]
with the queues and flags of \cref{def:queues}, and let the role at
$\Arr_m$ be final if link $m$ is final, and open with distance $d_m$ if
link $m$ is open. Then
\[
\Arr_{c+1}\to\Dep_{c+1}\to\Arr_{c+2}\to\dots\to\Arr_{c'}\to\Dep_{c'}
\]
is a block walk. Its entry label is $z_{c+1}$, its exit label is
$z_{c'}$, its label set is $\{z_m:m\in C\}$, and its internal advance is
$\sum_{m=c+2}^{c'}\lambda_m$.
\end{theorem}
\begin{proof}
Consecutive triples $\tau_k,\tau_{k+1}$ satisfy
$\tgt(\tau_k)=z_k=\src(\tau_{k+1})$, and $\tau_{m+1}$ has source $z_m$;
so $\rho_m$ and $\sigma_m$ are queues, empty or with source $z_m$, and
the displayed objects are states.

\emph{Start.} Since $c$ is a cut point, $J(c)=c$ and $\rho_{c+1}=()$;
and $f_{c+1}=0$ by \cref{lem:disjoint}(c).

\emph{Final roles.} Let $m\in C$ be final. The triples of $\rho_m$ lead
to labels $z_k$ with $k>m$, none of which is $z_m$; so the final role is
allowed. As $m$ is not open, $J(m)=\max(m,J(m-1))$, so $\rho_m$ and
$\sigma_m$ have the same triples. Their flags, $[\prv(k)\le m-1]$ and
$[\prv(k)\le m]$, could differ only if $\prv(k)=m$ for some $k>m$, which
is impossible for a final link. Hence the final role leads from $\Arr_m$
to $\Dep(z_m;\rho_m)=\Dep_m$.

\emph{Open roles.} Let $m\in C$ be open, $j=\nxt(m)$ and $d=d_m$. By
\eqref{eq:open}, $d\in\Ret(z_m)$ and
$\Loop(z_m,d)=(\tau_{m+1},\dots,\tau_j)$, a sequence of length $j-m$.
\begin{itemize}[leftmargin=2em]
\item[(R1)] If a triple $\tau_k$ of $\rho_m$ leads to $z_m$, then
$z_k=z_m$ with $k>m$, so $\prv(k)\ge m$ and the flag
$[\prv(k)\le m-1]$ of $\tau_k$ in $\rho_m$ is $0$.
\item[(R2)] Both $\rho_m$ and $\overline{\Loop}(z_m,d)$ are initial
segments of $(\tau_{m+1},\tau_{m+2},\dots)$.
\item[(R3)] The triples of $\rho_m$ leading to $z_m$ are the $\tau_k$
with $m<k\le J(m-1)$ and $z_k=z_m$. The least such $k$, if there is one,
is $j$ by the definition of $\nxt$, and $\tau_j$ is at position
$j-m=|\Loop(z_m,d)|$ of $\rho_m$.
\item[(R4)] If $f_m=1$, the label $z_m$ occurs at the three links
$\prv(m)<m<j$, so $\kap(z_m)\ge3$ by \cref{lem:cap}(b).
\end{itemize}
So the open role with distance $d$ is allowed. The merged queue
$\rho_m\sqcup\overline{\Loop}(z_m,d)$ has the triples
$\tau_{m+1},\dots,\tau_{\max(J(m-1),j)}$, and
$\max(J(m-1),j)=J(m)$ because $m$ is open with $\nxt(m)=j>m$; these are
the triples of $\sigma_m$. At a position $k$, $m<k\le J(m)$, the merged
flag is
\[
[\,k\le J(m-1)\text{ and }\prv(k)\le m-1\,]\ \vee\ [\,k=j\,].
\]
If $\prv(k)\le m-1$, then $\prv(k)$ is an open link with
$\nxt(\prv(k))=k$, whence $k\le J(m-1)$; so the first bracket equals
$[\prv(k)\le m-1]$. And $\prv(k)=m$ if and only if $k=j$. Therefore the
merged flag is $[\prv(k)\le m-1]\vee[\prv(k)=m]=[\prv(k)\le m]$, the flag
of $\tau_k$ in $\sigma_m$. Hence the open role leads from $\Arr_m$ to
$\Dep_m$.

\emph{Forced transitions and termination.} Let $c<m<c'$. As $m$ is not a
cut point, $J(m)\ge m+1$ and $\sigma_m$ is non-empty. Its first element
is $\tau_{m+1}=(z_m,z_{m+1},\lambda_{m+1})$ with flag
$[\prv(m+1)\le m]=f_{m+1}$, and its remainder consists of the $\tau_k$,
$m+1<k\le J(m)$, with flags $[\prv(k)\le m]$; this is $\rho_{m+1}$. So
$\Dep_m\to\Arr_{m+1}$ is the forced transition, of weight
$\lambda_{m+1}$, and $\Dep_m$ is not terminal. Finally $\sigma_{c'}=()$
because $c'$ is a cut point, so $\Dep_{c'}$ is terminal.

\emph{Conditions} (W1)--(W5). Fix a label $u$ occurring in the block. By
\cref{lem:disjoint}(b) all links of $W$ with label $u$ belong to $C$;
let there be $n_u$ of them. (W1) $f_m=0$ exactly when $m$ is the first
link with its label. (W2) $n_u\le\kap(u)$ by \cref{lem:cap}(b). (W3)
Only the last link with label $u$ is final. (W4) The open links with
label $u$ are all but the last, and $n_u-1\le\kap(u)-1$. (W5) The
distances $d_m$ of the open links with label $u$ add up to the
difference between the starts of the last and the first link with label
$u$, which is at most $|u|$ by \cref{lem:cap}(b).

The statements about the entry label, exit label, label set and internal
advance are read off from the construction.
\end{proof}

\begin{definition}[catalogue]\label{def:catalogue}
Let $\cW$ be the set of all block walks, $\cK=\{\key(\omega):\omega\in\cW\}$
the set of \emph{keys}, and for $k\in\cK$ let
$\Lmax(k)=\max\{\Lambda(\omega):\omega\in\cW,\ \key(\omega)=k\}$. The
\emph{catalogue} is the function $k\mapsto\Lmax(k)$ on $\cK$.
\end{definition}

\begin{corollary}[completeness of the catalogue]\label{cor:complete}
Let $C=\{c+1,\dots,c'\}$ be a block of a $Z_4$-free binary word, and let
$\key(C)=(z_{c+1},z_{c'},\{z_m:m\in C\})$. Then $\key(C)\in\cK$ and
\[
\sum_{m=c+2}^{c'}\lambda_m\le\Lmax(\key(C)).
\]
\end{corollary}
\begin{proof}
By \cref{thm:embedding} the block yields a block walk with this key and
this internal advance.
\end{proof}

\begin{fact}[catalogue]\label{fact:catalogue}
The search of \cref{lem:finite-walks} terminates. There are
$|\cW|=57\,052$ block walks and $|\cK|=55\,814$ keys; the longest walk
has $20$ arrivals. The catalogue is the table supplied in the file
\texttt{blocks\_catalog.tsv.gz} (\cref{app:formats}). In particular
$\Lmax(0^7,0^7,\{0^7\})=7$.
\end{fact}
For orientation: $3\,500$ keys are of the form $(z,z,\{z\})$ with
$\Lmax=0$ (a label that occurs once), the label sets have at most $16$
elements, and the largest value of $\Lmax$ is $81$.

\begin{table}[ht]
\centering
\small
\begin{tabular}{@{}ll@{}}
\toprule
symbol & meaning\\
\midrule
$\cF$, $\cZ=\cM_3$ & $Z_3$-free binary words; labels (minimal $Z_3$-instances)\\
$\fl z$ & the word $z$ without its first letter\\
$(p_i,s_i,e_i)$, $z_i$, $\lambda_i$ & link $i$: restart position, start and end of its label; label; advance\\
$g(z)$, $\tail(z)$, $\kap(z)$ & bounds for the first advance, the tail, the number of occurrences\\
$\cT$, $\tau_m=(z_{m-1},z_m,\lambda_m)$ & transition triples; triple of link $m$\\
$\Dist(z)$, $\Ret(z)$, $\Loop(z,d)$ & admissible and first-return distances; forced loop\\
$\nxt$, $\prv$, $J$ & next/previous link with the same label; reach of pending loops\\
$\rho_m$, $\sigma_m$, $f_m$ & arrival queue, departure queue and arrival flag of link $m$\\
$\Arr(z;\rho;f)$, $\Dep(z;\sigma)$ & states of the automaton\\
$\cK$, $\Lmax$ & keys $(a,b,S)$ of block walks; catalogue\\
$G$, $\wt(j)$, $\val(P)$ & block graph; weight of an arc; value of a path\\
$D$, $Q$, $r_j$, $\rp{j}$, $\rn{j}$ & potential table, scale, reduced cost, excess, omission price\\
$\Phi_Q(D)$, $\loss_{D,Q}(P)$ & bound and loss of a path under a table\\
\bottomrule
\end{tabular}
\caption{Main notation.}
\label{tab:notation}
\end{table}

\section{From words to weighted paths}\label{sec:paths}
The catalogue replaces each block by a single weighted arc. Further arcs
account for the transition between consecutive blocks, the first advance
and the tail.

\begin{definition}[block graph and valid paths]\label{def:graph}
The directed multigraph $G$ has the vertices $\vin z$ and $\vout z$ for
$z\in\cZ$ and two further vertices $\START$ and $\END$. Its arcs, with
non-negative integer \emph{weights} $\wt(j)$, are:
\begin{center}
\begin{tabular}{@{}llll@{}}
\toprule
kind & one arc $j$ for each & from $\to$ to & $\wt(j)$\\
\midrule
block arc & key $(a,b,S)\in\cK$ & $\vin a\to\vout b$ & $\Lmax(a,b,S)$\\
triple arc & triple $(y,z,\lambda)\in\cT$ & $\vout y\to\vin z$ & $\lambda$\\
start arc & label $z\in\cZ$ & $\START\to\vin z$ & $g(z)$\\
end arc & label $y\in\cZ$ & $\vout y\to\END$ & $\tail(y)$\\
\bottomrule
\end{tabular}
\end{center}
Arcs with the same endpoints are distinct arcs. The \emph{label set} of
a block arc $(a,b,S)$ is $S$. A \emph{valid path} is a directed path
from $\START$ to $\END$ that visits no vertex twice and whose block arcs
have pairwise disjoint label sets. The \emph{value} of a valid path $P$
is $\val(P)=\sum_{j\in P}\wt(j)$, and a label is \emph{covered} by $P$ if
it belongs to the label set of a block arc of $P$.
\end{definition}
By \cref{fact:tree,fact:triples,fact:catalogue}, $G$ has $7\,006$
vertices and $55\,814+77\,016+3\,502+3\,502=139\,834$ arcs. Every path
from $\START$ to $\END$ has the form
\[
\START\to\vin{a_1}\to\vout{b_1}\to\vin{a_2}\to\dots\to\vin{a_K}\to\vout{b_K}\to\END
\qquad(K\ge1),
\]
alternating block arcs $\vin{a_i}\to\vout{b_i}$ with triple arcs
$\vout{b_{i-1}}\to\vin{a_i}$. Visiting no vertex twice does not by
itself make the label sets disjoint, since two blocks may share a label
that is neither an entry nor an exit; disjointness is a separate
requirement, and it is essential in \cref{lem:loss}.

\begin{proposition}[word to path]\label{prop:word-path}
Let $W$ be a $Z_4$-free binary word with $r\ge1$ links, with blocks
$C_1,\dots,C_K$ and cut points $0=c_0<\dots<c_K=r$, and let
$(a_i,b_i,S_i)=\key(C_i)$. Let $P(W)$ consist of the start arc of
$a_1=z_1$, the block arcs $(a_i,b_i,S_i)$ for $1\le i\le K$, the triple
arcs $\tau_{c_{i-1}+1}=(b_{i-1},a_i,\lambda_{c_{i-1}+1})$ for
$2\le i\le K$, and the end arc of $b_K=z_r$. Then $P(W)$ is a valid path
and
\[
|W|\le\val(P(W)).
\]
\end{proposition}
\begin{proof}
The keys belong to $\cK$ by \cref{cor:complete} and the triples to $\cT$
by \cref{lem:triples}, so these are arcs of $G$, and they form a path
from $\START$ to $\END$. The sets $S_i$ are pairwise disjoint by
\cref{lem:disjoint}(b). Since $a_i,b_i\in S_i$, the $a_i$ are distinct
and the $b_i$ are distinct, so no vertex is visited twice. By
\eqref{eq:length}, sorting the links into first links of blocks and
other links,
\begin{align*}
|W|&=\lambda_1+\sum_{i=2}^{K}\lambda_{c_{i-1}+1}
   +\sum_{i=1}^{K}\ \sum_{m=c_{i-1}+2}^{c_i}\lambda_m
   +\bigl|W[p_{r+1}..|W|]\bigr|\\
&\le g(a_1)+\sum_{i=2}^{K}\lambda_{c_{i-1}+1}
   +\sum_{i=1}^{K}\Lmax(a_i,b_i,S_i)+\tail(b_K)=\val(P(W)),
\end{align*}
using \cref{lem:cap}(a) for the first and last terms and
\cref{cor:complete} for the blocks.
\end{proof}
The maxima $g$, $\tail$ and $\Lmax$ need not be attained simultaneously
by any word, and a valid path need not come from a word. Neither matters
for an upper bound.

\begin{corollary}\label{cor:reduction}
If every valid path has value at most $V$, then every $Z_4$-free binary
word has length at most $\max(28,V)$.
\end{corollary}
\begin{proof}
A word without links is $Z_3$-free, hence of length at most $28$ by
\cref{fact:tree}; for the others apply \cref{prop:word-path}.
\end{proof}

\section{The upper bound}\label{sec:upper}
It remains to bound the value of valid paths. This is a longest-path
problem with a packing constraint on labels. We do not solve it; we
exhibit two certificates and combine them.

\subsection{Potential tables and the loss identity}\label{sec:potentials}

\begin{definition}[potential table]\label{def:potential}
A \emph{potential table} $D=(\pi^{\rm in},\pi^{\rm out},\eta,\mu,\nu)$
consists of integers $\pi^{\rm in}_z$, $\pi^{\rm out}_z$ and
$\eta_z\ge0$ for each $z\in\cZ$, and two integers $\mu,\nu$. For an arc
$j$ let
\[
a_j(D)=
\begin{cases}
-\pi^{\rm in}_a+\pi^{\rm out}_b+\sum_{z\in S}\eta_z
   & \text{if $j$ is the block arc $(a,b,S)$,}\\[2pt]
\pi^{\rm in}_z-\pi^{\rm out}_y & \text{if $j$ is the triple arc $(y,z,\lambda)$,}\\[2pt]
\pi^{\rm in}_z+\mu & \text{if $j$ is the start arc of $z$,}\\[2pt]
-\pi^{\rm out}_y+\nu & \text{if $j$ is the end arc of $y$.}
\end{cases}
\]
For a positive integer \emph{scale} $Q$, the \emph{reduced cost} of $j$
is $r_j=a_j(D)-Q\,\wt(j)$. Its positive part $\rp{j}=\max(r_j,0)$ is
the \emph{excess} of $j$, its negative part $\rn{j}=\max(-r_j,0)$ is
the \emph{omission price} of $j$, and
\[
\Phi_Q(D)=\mu+\nu+\sum_{z\in\cZ}\eta_z+\sum_{j}\rn{j},
\]
the last sum being over all arcs of $G$.
\end{definition}
The numbers $\eta_z$ are prices for covering a label: a path can collect
each of them at most once, because its label sets are disjoint. The
omission prices account for the arcs that are worth more than the
potentials allow.

\begin{lemma}[loss identity]\label{lem:loss}
Let $D$ be a potential table and $Q$ a scale. For every valid path $P$,
\[
Q\,\val(P)=\Phi_Q(D)-\loss_{D,Q}(P),\qquad
\loss_{D,Q}(P)=\sum_{z\text{ not covered by }P}\eta_z
  +\sum_{j\notin P}\rn{j}+\sum_{j\in P}\rp{j},
\]
and all terms of $\loss_{D,Q}(P)$ are non-negative integers. In
particular $\val(P)\le\Phi_Q(D)/Q$. Moreover, if $\val(P)\ge V$ and
$B=\Phi_Q(D)-QV$, then
\begin{enumerate}[label=\textup{(\roman*)},leftmargin=2em]
\item every arc of $P$ has excess at most $B$;
\item every arc with omission price greater than $B$ belongs to $P$;
\item every label $z$ with $\eta_z>B$ is covered by $P$.
\end{enumerate}
\end{lemma}
\begin{proof}
Let the block arcs of $P$ be $(a_i,b_i,S_i)$, $1\le i\le K$, in order.
In $\sum_{j\in P}a_j(D)$ the start arc contributes
$\pi^{\rm in}_{a_1}+\mu$, the $i$th block arc contributes
$-\pi^{\rm in}_{a_i}+\pi^{\rm out}_{b_i}+\sum_{z\in S_i}\eta_z$, the
triple arc after it contributes $\pi^{\rm in}_{a_{i+1}}-\pi^{\rm out}_{b_i}$,
and the end arc contributes $-\pi^{\rm out}_{b_K}+\nu$. All vertex
potentials cancel, and since the $S_i$ are pairwise disjoint,
\[
\sum_{j\in P}a_j(D)=\mu+\nu+\sum_{z\text{ covered by }P}\eta_z .
\]
Now $Q\,\wt(j)=a_j(D)-r_j$ and $r_j=\rp{j}-\rn{j}$. As $P$ uses
each of its arcs once,
\begin{align*}
\Phi_Q(D)-Q\,\val(P)
&=\sum_{z\text{ not covered}}\eta_z+\sum_j\rn{j}+\sum_{j\in P}\bigl(\rp{j}-\rn{j}\bigr)\\
&=\sum_{z\text{ not covered}}\eta_z+\sum_{j\notin P}\rn{j}+\sum_{j\in P}\rp{j}.
\end{align*}
If $\val(P)\ge V$, the loss is at most $B$, and no single non-negative
term can exceed it; this gives (i)--(iii).
\end{proof}
The identity holds for every table of the stated form. Finding a table
with small $\Phi$ is an optimisation problem; checking a given table
only requires the reduced costs of all arcs.

\subsection{Combining two tables}\label{sec:cut-lemma}
Two tables with the same bound may tolerate different arcs. A path of
large value must be tolerated by both.

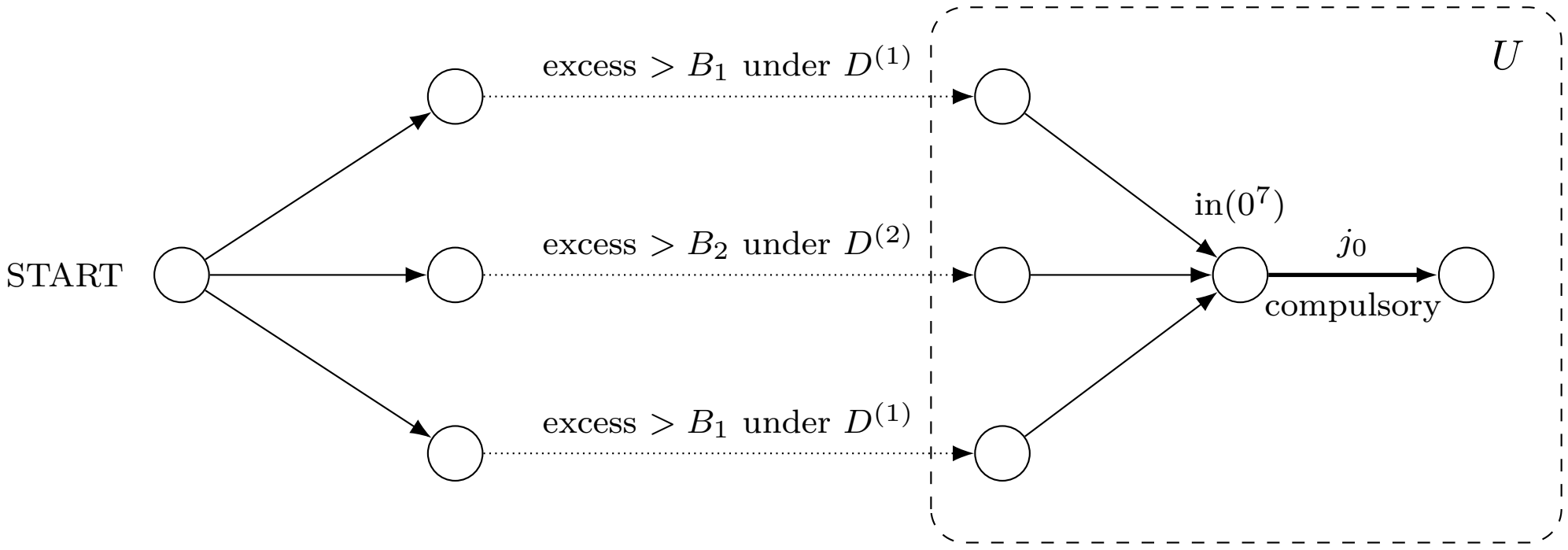
\begin{figure}[ht]
\centering
\begin{tikzpicture}[
  v/.style={draw,circle,inner sep=1.2pt,minimum size=4.6mm},
  >={Latex[length=1.8mm]}]
\node[v] (s) at (0,0) {};
\node[font=\scriptsize,anchor=east] at (-0.35,0) {$\START$};
\node[v] (o1) at (2.3,1.5) {};
\node[v] (o2) at (2.3,0) {};
\node[v] (o3) at (2.3,-1.5) {};
\draw[->] (s) -- (o1); \draw[->] (s) -- (o2); \draw[->] (s) -- (o3);
\draw[rounded corners=8pt,dashed] (6.3,-2.25) rectangle (11.6,2.25);
\node[font=\small] at (11.15,1.85) {$U$};
\node[v] (u1) at (6.9,1.5) {};
\node[v] (u2) at (6.9,0) {};
\node[v] (u3) at (6.9,-1.5) {};
\node[v] (a) at (8.9,0) {};
\node[v] (b) at (10.8,0) {};
\node[font=\scriptsize,anchor=south] at (8.9,0.3) {$\vin{0^7}$};
\draw[->,line width=1pt] (a) -- node[above,font=\scriptsize]{$j_0$} node[below,font=\scriptsize]{compulsory} (b);
\draw[->] (u1) -- (a); \draw[->] (u2) -- (a); \draw[->] (u3) -- (a);
\draw[->,densely dotted] (o1) -- node[above,font=\scriptsize]{excess $>B_1$ under $D^{(1)}$} (u1);
\draw[->,densely dotted] (o2) -- node[above,font=\scriptsize]{excess $>B_2$ under $D^{(2)}$} (u2);
\draw[->,densely dotted] (o3) -- node[above,font=\scriptsize]{excess $>B_1$ under $D^{(1)}$} (u3);
\end{tikzpicture}
\caption{The two-table cut, schematically. A valid path of value at least
$V$ must use the arc $j_0$, whose initial vertex lies in $U$. Every arc
entering $U$ (dotted) exceeds the budget of at least one of the two
tables, so no arc that such a path may use enters $U$. This is a sketch
of the argument, not a picture of the actual graph.}
\label{fig:cut}
\end{figure}

\begin{lemma}[two-table cut]\label{lem:two-cut}
Let $V$ be an integer, let $D^{(1)},D^{(2)}$ be potential tables with
scales $Q_1,Q_2$, and suppose the \emph{budgets}
$B_\ell=\Phi_{Q_\ell}(D^{(\ell)})-Q_\ell V$ are non-negative. Call an arc
\emph{affordable} if its excess under $D^{(\ell)}$ is at most $B_\ell$
for both $\ell=1,2$, and let $\cA$ be the set of affordable arcs.
Suppose that
\begin{itemize}[leftmargin=2em]
\item some arc $j_0$ has omission price greater than $B_\ell$ under
$D^{(\ell)}$ for at least one $\ell$, and
\item there is a set $U$ of vertices with $\START\notin U$, containing
the initial vertex of $j_0$, such that no affordable arc goes from a
vertex outside $U$ to a vertex in $U$.
\end{itemize}
Then every valid path has value at most $V-1$.
\end{lemma}
\begin{proof}
Let $P$ be a valid path with $\val(P)\ge V$. By \cref{lem:loss}(ii),
$j_0\in P$; by \cref{lem:loss}(i), applied to each table, all arcs of
$P$ are affordable. The path starts at $\START\notin U$ and reaches the
initial vertex of $j_0$, which is in $U$; so one of its arcs goes from
outside $U$ into $U$. This is an affordable arc entering $U$, a
contradiction. Values are integers, so $\val(P)\le V-1$.
\end{proof}
The two budgets are separate constraints on the same path; they are not
added. Any set $U$ with the stated properties suffices; it need not be
the set of all vertices that cannot be reached from $\START$ by
affordable arcs. If a budget were negative, \cref{lem:loss} alone would
give $\val(P)\le V-1$. \Cref{fig:cut} illustrates the argument.

\subsection{The two certificates}\label{sec:certificates}
Two tables are supplied as files (\cref{app:formats}): $D_0$, used with
scale $1$, and $D_*$, used with scale $Q=10^8$. Let $j_0$ be the block
arc with key $(0^7,0^7,\{0^7\})$; it goes from $\vin{0^7}$ to
$\vout{0^7}$ and has weight $7$ (\cref{fact:catalogue}, \cref{ex:walks}).

\begin{fact}[the certificates]\label{fact:certs}
Both supplied tables are potential tables in the sense of
\cref{def:potential} (integer entries, $\eta\ge0$), and
\[
\Phi_1(D_0)=18\,616,\qquad
\Phi_Q(D_*)=1\,861\,600\,000\,083=18\,616\,Q+83 .
\]
The omission price of $j_0$ under $D_0$ is $25$. For $V=18\,615$ the
budgets are $B_0=1$ and $B_*=100\,000\,083$. The supplied set $U$ of
$2\,608$ vertices does not contain $\START$ and contains $\vin{0^7}$.
Exactly $14\,586$ arcs go from a vertex outside $U$ to a vertex in $U$;
of these, $1\,024$ have excess at most $B_0$ under $D_0$, and
\[
\min\bigl\{\text{excess under $D_*$ of }j:\ j\text{ enters }U,\ 
  \text{excess of $j$ under $D_0$ is at most }1\bigr\}=100\,126\,431>B_* .
\]
Hence no affordable arc enters $U$.
\end{fact}

\begin{theorem}[upper bound]\label{thm:upper}
Every valid path has value at most $18\,614$. Consequently every
$Z_4$-free binary word has length at most $18\,614$.
\end{theorem}
\begin{proof}
Apply \cref{lem:two-cut} with $V=18\,615$, the tables $D_0$ and $D_*$,
the arc $j_0$ (whose omission price $25$ under $D_0$ exceeds $B_0=1$) and
the set $U$; the hypotheses are \cref{fact:certs}. Then use
\cref{cor:reduction}.
\end{proof}

\begin{remark}[what each table contributes]\label{rem:tables}
By \cref{lem:loss}, $D_0$ alone gives $\val(P)\le18\,616$ and $D_*$
alone gives $\val(P)\le18\,616+83\cdot10^{-8}$, the same integer bound.
For the set $U$, the first table leaves $1\,024$ entering arcs within
its budget and the second leaves $78$, but no arc is within both. In
terms of a single inequality: a valid path of value at least $18\,615$
would have to enter $U$ through an arc of excess at most $1$ under $D_0$,
hence of excess at least $100\,126\,431$ under $D_*$, and
\cref{lem:loss} for $D_*$ would give
\[
\val(P)\le\frac{1\,861\,600\,000\,083-100\,126\,431}{10^8}
 =18\,614.998\,736\,52<18\,615 .
\]
The margin is $126\,348$ units of the scale $10^8$.
\end{remark}

\section{The lower bound and the main theorem}\label{sec:lower}
The lower bound is given by one explicit word. Checking it does not
involve the graph $G$ or the catalogue.

\subsection{Zimin types}
For a non-empty word $u$, the \emph{Zimin type} $\type(u)$ is the
largest $n$ such that $u$ is a $Z_n$-instance; put $\type(\eps)=0$.

\begin{lemma}\label{lem:mono}
\begin{enumerate}[label=\textup{(\alph*)},leftmargin=2em]
\item Every $Z_{n+1}$-instance is a $Z_n$-instance. Hence a non-empty
word $u$ is a $Z_n$-instance if and only if $\type(u)\ge n$.
\item If $v'$ is a $Z_n$-instance and $v'$ is a border of $v$ or
$v'=v$, then $v$ is a $Z_n$-instance.
\end{enumerate}
\end{lemma}
\begin{proof}
(a) By induction on $n$. A $Z_2$-instance is non-empty, hence a
$Z_1$-instance. For $n\ge2$, a $Z_{n+1}$-instance is $vcv$ with $v$ a
$Z_n$-instance and $c\ne\eps$ (\cref{lem:recursive}); by induction $v$ is
a $Z_{n-1}$-instance, so $vcv$ is a $Z_n$-instance. (b) For $n=1$ there
is nothing to prove. For $n\ge2$ write $v'=xcx$ with $x$ a
$Z_{n-1}$-instance and $c\ne\eps$. Then $x$ is a prefix and a suffix of
$v$ and $2|x|<|v'|\le|v|$, so $v=xc'x$ with $c'\ne\eps$.
\end{proof}

\begin{lemma}[type recurrence; Rytter--Shur]\label{lem:shortborder}
Let $u\ne\eps$. If $u$ has no short border, then $\type(u)=1$. Otherwise
$\type(u)=1+\type(v)$, where $v$ is the longest short border of $u$.
\end{lemma}
\begin{proof}
By \cref{lem:recursive}, $\type(u)\ge2$ if and only if $u$ has a short
border. Let $v$ be the longest short border and $k=\type(v)$. Then
$u=vcv$ with $c\ne\eps$, so $u$ is a $Z_{k+1}$-instance. Conversely, if
$u$ is a $Z_{m+1}$-instance, it has a short border $v'$ that is a
$Z_m$-instance; $v'$ is a prefix and a suffix of $u$ of length at most
$|v|$, hence a border of $v$ or equal to $v$, and $v$ is a
$Z_m$-instance by \cref{lem:mono}(b). So $m\le k$.
\end{proof}
This is \cite[Lemma~2.2]{RytterShur2015}; we include the proof because
the lower bound rests on it. The longest short border of every prefix of
a word can be maintained while reading the word, by the usual
failure-function technique restricted to borders shorter than half the
prefix \cite[Section~2]{RytterShur2015}; with it, the types of all
prefixes of a word of length $\ell$ are obtained in $O(\ell)$ steps.

\subsection{The witness}

\begin{fact}[the witness]\label{fact:witness}
The file \texttt{w18614.txt} contains a binary word $w$ of length
$18\,614$, identified by the hash given in \cref{app:formats}. Each of
its $\binom{18\,615}{2}=173\,249\,805$ non-empty factors, counted by
position, has Zimin type at most $3$.
\end{fact}

\begin{proposition}\label{prop:lower}
The word $w$ is $Z_4$-free. Hence $f(4,2)\ge18\,615$.
\end{proposition}
\begin{proof}
By \cref{lem:mono}(a), a factor is a $Z_4$-instance if and only if its
type is at least $4$.
\end{proof}
\Cref{fact:witness} is checked by computing, for every suffix of $w$,
the types of all its prefixes with the recurrence of
\cref{lem:shortborder}. A second check uses a different criterion
(\cref{lem:spaced}): it lists all occurrences of the $3\,502$ labels in
$w$ and verifies that the first and the last occurrence of each label
start at distance at most its length.

\subsection{Proof of the main theorem and a consequence}\label{sec:main-proof}
\begin{proof}[Proof of \cref{thm:main}]
By \cref{thm:upper} every $Z_4$-free binary word has length at most
$18\,614$, and by \cref{prop:lower} the word $w$ attains this length.
\end{proof}

\begin{corollary}[longest words are tight everywhere]\label{cor:extremal-tightness}
Let $W$ be a $Z_4$-free binary word of length $18\,614$, with $r$ links
and blocks $C_1,\dots,C_K$. Then $\val(P(W))=|W|$, and
\[
\lambda_1=g(z_1),\qquad \bigl|W[p_{r+1}..|W|]\bigr|=\tail(z_r),\qquad
\sum_{m\in C_i,\ m\ne\min C_i}\lambda_m=\Lmax(\key(C_i))\quad(1\le i\le K).
\]
\end{corollary}
\begin{proof}
$W$ has a link, since $|W|>28$. By \cref{prop:word-path,thm:upper},
$18\,614=|W|\le\val(P(W))\le18\,614$. The difference
$\val(P(W))-|W|$ in the proof of \cref{prop:word-path} is the sum of the
non-negative numbers $g(z_1)-\lambda_1$, $\tail(z_r)-|W[p_{r+1}..|W|]|$
and $\Lmax(\key(C_i))-\sum_{m\in C_i,\,m\ne\min C_i}\lambda_m$; all of
them vanish.
\end{proof}
These are necessary conditions satisfied by every longest avoiding word,
not a description of all such words.

\begin{remark}[the witness seen through the reduction]\label{rem:witness}
The following figures are not used in the proof; they are recomputed by
the third program of the verification kit (\cref{app:kit}) and show how
tight the upper-bound argument is. The scan of $w$ has $4\,694$ links, carrying
$3\,013$ distinct labels, and a tail of length $23$; they form $1\,379$
blocks, of which $975$ consist of a single link and the largest have
$12$ links. In accordance with \cref{cor:extremal-tightness},
$\val(P(w))=18\,614$. By \cref{lem:loss} the loss of $P(w)$ is $2$ under
$D_0$ and $2Q+83$ under $D_*$. The path $P(w)$ enters the set $U$ of
\cref{fact:certs} exactly once, through an arc whose excess is $1$ under
$D_0$ and $100\,126\,431$ under $D_*$, the minimum appearing there. A
valid path of value $18\,615$ would have budgets $1$ and $Q+83$ instead
of $2$ and $2Q+83$; it could still afford the first excess but not the
second.
\end{remark}

\subsection{Two questions}\label{sec:questions}
The proof determines the maximal length but says little about the words
attaining it. \emph{How many binary $Z_4$-free words of length $18\,614$
are there, and what do they have in common?} \Cref{cor:extremal-tightness}
gives necessary conditions, and \cref{rem:witness} describes one such
word. Secondly, the reduction of \cref{sec:scan,sec:blocks,sec:paths}
uses the binary alphabet and the rank $4$ only through the finite list of
$Z_3$-free binary words. \emph{Is a reduction of this kind practicable
for other parameters, for instance for $f(4,3)$?} We have not examined
this.

\section{Verification, formal proof and use of AI systems}\label{sec:verification}

\subsection{What the programs establish}\label{sec:finite-facts}
The finite facts are established by the programs of an accompanying
verification kit (\cref{app:kit}). The division of labour is as follows.

\emph{Supplied data.} Four objects are supplied as files: the word $w$,
the tables $D_0$ and $D_*$, and the set $U$. They are certificates: the
proof needs only the properties stated in
\cref{fact:certs,fact:witness}, which are checked directly. The
catalogue is also supplied as a file, but it is not trusted: it is
recomputed and compared.

\emph{Recomputed objects.} Everything else is reconstructed from the
definitions of \cref{sec:scan,sec:blocks,sec:paths}: the tree $\cF$ and
the boundary words (\cref{lem:enum-tree}), the labels and the numbers
$g$, $\tail$, $\kap$, the triples $\cT$, the loops, all block walks
(\cref{lem:finite-walks}), the catalogue and the $139\,834$ arcs of $G$.
\Cref{app:procedures} specifies each computation. The two enumerations
are exhaustive by \cref{lem:enum-tree,lem:finite-walks}; a depth guard
makes the first one fail rather than stop early.

\emph{Checks.} With these objects the programs evaluate the reduced
costs of all arcs under both tables and the numbers $\Phi_1(D_0)$,
$\Phi_Q(D_*)$; they check the sign conditions of \cref{def:potential},
the omission price of $j_0$, and that no affordable arc enters the
supplied set $U$. They also recompute the set of all vertices not
reachable from $\START$ by affordable arcs and find it equal to $U$; the
proof does not need this equality. All arithmetic is in exact integers;
the scale $Q=10^8$ is part of the certificate, not a rounding device.
The word is checked as described after \cref{prop:lower}.

\emph{Redundancy and its limits.} The upper-bound computations are
carried out by three programs. The second was written from the
definitions of an earlier edition of this paper and the third from those
of the present one, each within the same project and after its author
had read the earlier programs. The three share no code, but they are not
independent in the sense of having been written in ignorance of one
another. Each of them enumerates the block walks from all $3\,502$ entry
labels and compares the resulting table with the supplied catalogue key
by key and value by value: a missing key, an additional key or a
different value is an error, and no count or hash is used in place of
this comparison. The outputs of the first two programs are also compared
with each other on all arcs (endpoints, weights, label sets), on the
reduced costs under $D_0$ and on the set $U$; the remaining intermediate
objects and the inequalities for $D_*$ are recomputed and checked by
each program separately. The third program evaluates both tables on the
arcs formed from the catalogue and from its own triples, and recomputes
$U$. The all-factor check of $w$ is a separate program, which first
tests its implementation of \cref{lem:shortborder} against a direct
evaluation of the definition on all binary words of length at most $16$.

\emph{Negative controls.} The first two programs apply fifteen
deliberate corruptions to the tables, the cut and the word and verify
that each is rejected; these exercise the checking of the certificates.
The third program applies four corruptions to the supplied catalogue and
verifies that the comparison of the two tables rejects each: the key
$(0^7,0^7,\{0^7\})$ is deleted; its value is lowered from $7$ to $6$;
its value is raised to $8$; a key that no block walk has is added. The
first two corruptions are rejected a second time by the block of the
word $0^{14}$ (\cref{ex:walks}), whose key is then absent, respectively
whose internal advance $7$ then exceeds the recorded value. The third
program also compares with the catalogue the blocks of all $Z_4$-free
binary words of length $20$ and of several thousand random $Z_4$-free
words of length up to $1\,500$. No such test can
show that an enumeration is complete: completeness rests on
\cref{lem:enum-tree,lem:finite-walks}, and the agreement of the three
programs guards against errors of implementation, not against an error
shared by the definitions that they implement.

\emph{What is not computed.} No program of the kit verifies the general
statements of \cref{sec:prelim,sec:scan,sec:blocks,sec:paths,sec:upper};
they are proved in the text. Their formal counterparts are theorems of
the Lean development described next.

\subsection{The formal proof in Lean}\label{sec:lean}
\Cref{thm:main} has been formalized and proved in the proof assistant
Lean~4 \cite{MouraUllrich2021}, version~4.19.0, with its mathematical
library Mathlib \cite{Mathlib2020}. The development accompanies this
paper (\cref{sec:availability,app:lean}).

\emph{The statement.} A binary word is a list of Booleans. The file
\lean{Zimin/Words.lean} defines the patterns over the variables
$0,1,2,\dots$ by $\mathtt{zimin}\;0=()$ and
$\mathtt{zimin}\;(n+1)=\mathtt{zimin}\;n\cdot(n)\cdot\mathtt{zimin}\;n$,
so that $\mathtt{zimin}\;n$ is $Z_n$ with $x_{i+1}$ renamed $i$; the
predicate $\mathtt{MorphicInstance}\;n\;v$, which says that $v$ is the
image of $\mathtt{zimin}\;n$ under a substitution of words for the
variables whose values at $0,\dots,n-1$ are non-empty (equal values are
allowed); the predicate $\mathtt{Factor}\;v\;w$, which says that $w=avb$
for some words $a$ and $b$; and $\mathtt{MorphicFree}\;n\;w$, which says
that no $v$ satisfies both $\mathtt{MorphicInstance}\;n\;v$ and
$\mathtt{Factor}\;v\;w$. These are the notions of \cref{sec:result}. The
two final theorems, in the file \lean{Zimin/Main.lean}, are
\begin{align*}
&\mathtt{longest\_Z4\_free\_binary\_word}:\\
&\qquad\bigl(\exists w,\ |w|=18\,614\ \wedge\ \mathtt{MorphicFree}\;4\;w\bigr)\ \wedge\
  \bigl(\forall w,\ \mathtt{MorphicFree}\;4\;w\to|w|\le18\,614\bigr),\\[3pt]
&\mathtt{f\_4\_2}:\\
&\qquad\bigl(\forall w,\ |w|=18\,615\to\exists v,\ \mathtt{MorphicInstance}\;4\;v\wedge\mathtt{Factor}\;v\;w\bigr)\ \wedge{}\\
&\qquad\forall m,\ \bigl(\forall w,\ |w|=m\to\exists v,\ \mathtt{MorphicInstance}\;4\;v\wedge\mathtt{Factor}\;v\;w\bigr)\to18\,615\le m,
\end{align*}
where $w$ and $v$ range over binary words, $m$ over the natural numbers,
and $|w|$ is the length of the list $w$. The first theorem is the first
sentence of \cref{thm:main}. The second says that $18\,615$ is the least
$N$ such that every binary word of length $N$ contains $Z_4$, which is
the definition of $f(4,2)$. A reader who wishes to rely on the formal
proof has to compare with \cref{sec:result} only these four definitions
and two statements.

\emph{What is trusted.} Lean accepts a theorem only when its kernel, a
small program, has checked a complete proof term. All computations of
the present proof are evaluations of closed terms by the kernel itself
(the large ones through the tactic \texttt{decide} with the option
\texttt{kernel}). The
development does not use \texttt{native\_decide}, which would trust
compiled code; it contains no \texttt{sorry} and declares no axiom. The
two final theorems depend on the three standard axioms \texttt{propext},
\texttt{Classical.choice} and \texttt{Quot.sound}, and on no other. What
remains to be trusted is the kernel (in two implementations,
\cref{sec:kernel}), the reading of the definitions and statements above,
and the machines on which the kernels ran.

\emph{The route.} The formal proof follows the route of this paper, and
the comments of its source files cite the statements of this paper by
their numbers. \Cref{tab:lean,tab:lean-finite} list the correspondence.
The formal proof differs from the presentation above in four respects.
\begin{itemize}[leftmargin=2em]
\item \emph{The numerical parameters enter as bounds.} The general
theorems are proved for arbitrary functions that bound from above the
quantities $\kap$, $g$, $\tail$ of \cref{def:weights} and the internal
advances of the block walks with a given key; this is all that the proofs
of \cref{thm:embedding} and \cref{prop:word-path} use. The finite facts
supply such bounds.
\item \emph{The finite facts are checks by the kernel.} The kernel
evaluates checking functions on data stored in the source files, and a
proved lemma states what a successful check means. For
\cref{fact:tree} the $77\,381$ words are stored; the kernel checks that
each of them is $Z_3$-free and that each of its two extensions by a
letter is in the list or contains $Z_3$, and the formal counterpart of
\cref{lem:enum-tree} concludes that the list is $\cF$, length by length
up to $28$ and then for all lengths. For
\cref{fact:catalogue} the kernel runs, from each of the $1\,751$ entry
labels that begin with $0$, a search that visits every block walk of
\cref{lem:finite-walks} with this entry label, and possibly further
branches, and checks at every walk it completes that the $55\,814$ block
arcs of the stored graph include an arc with the key of the walk and with
weight at least its internal advance; the result is transferred to the
complementary entry labels through the symmetry of the stored tables
under the exchange of the two letters, which is checked as well. The
formal proof thus establishes the inequality of \cref{cor:complete} for
the stored weights. It does not establish the remaining assertions of
\cref{fact:catalogue}---the exact numbers of block walks and of keys, the
length of the longest walk, and the fact that every stored key and weight
is attained---which the upper bound does not need. For \cref{fact:certs}
the stored data
are the $139\,834$ arcs with their endpoints, weights and label sets, the
two tables and the set $U$; the kernel evaluates $\Phi$ for both tables
and checks, arc by arc, that every arc entering $U$ has excess greater
than $1$ under $D_0$ or greater than $100\,000\,083$ under $D_*$. This is
the last sentence of \cref{fact:certs}; the counts $2\,608$, $14\,586$
and $1\,024$ and the minimum $100\,126\,431$ stated there are not part of
the formal proof.
\item \emph{The stored graph is numerical.} Its arcs carry numbers for
their endpoints and labels. Every arc of the graph of \cref{def:graph},
formed with the bounds above, is shown to be matched by a stored arc
with the corresponding endpoints, no labels other than its own and at
least its weight; a general lemma then sends valid paths to valid paths
of the stored graph of at least the same value.
\Cref{lem:loss,lem:two-cut} are proved for arbitrary graphs of this
kind, and the first sentence of \cref{thm:upper} for the stored one.
\item \emph{The witness is checked by distances.} The lower bound uses
the criterion of \cref{lem:spaced} instead of Zimin types: for every
label $z$ the kernel verifies that all occurrences of $z$ in the word
start in one interval of $|z|+1$ consecutive positions.
\Cref{lem:mono,lem:shortborder} are not formalized.
\end{itemize}
Also not formalized are the illustrations that follow the first
equivalence in \cref{lem:recursive}, \cref{lem:spaced} for $n\ne3$,
\cref{cor:patterns,cor:extremal-tightness},
\cref{rem:tables,rem:witness}, the descriptive figures that the proof
does not use, and the programs of the kit.

\begin{table}[t]
\centering
\footnotesize
\setlength{\tabcolsep}{4pt}
\begin{tabular}{@{}>{\raggedright\arraybackslash}p{0.225\textwidth}>{\raggedright\arraybackslash}p{0.40\textwidth}>{\raggedright\arraybackslash}p{0.325\textwidth}@{}}
\toprule
this paper & Lean theorems & file in \lean{Zimin/}\\
\midrule
\cref{def:instance}, \cref{lem:recursive} (first equivalence) & \lean{morphic_recursive}, \lean{instance_iff_morphic} & \lean{Words.lean}\\
\cref{lem:window} & \lean{window}, \lean{free_window} & \lean{Words.lean}\\
\cref{lem:spaced} for $n=3$ & \lean{contains4_iff_spaced} & \lean{F42/BlockWalks/Spaced.lean}\\
\cref{lem:leaf}(a), (c), converse & \lean{boundary_factor_suffix}, \lean{boundary_shortest_minimal}, \lean{minimal_boundary}, \lean{minimal_self_shortest} & \lean{F42/Semantics.lean}\\
\cref{lem:enum-tree} & \lean{free_extension_iff}, \lean{closure_complete_upto} & \lean{F42/Semantics.lean}, \lean{F42/Z3Upto11/Bounded.lean}\\
\cref{def:chain}, \cref{lem:chain} & \lean{scan_exists_unique}, \lean{scan_links}, \lean{scan_mono}, \lean{scan_restarts}, \lean{scan_partition}, \lean{scan_tail}, \lean{scan_prefixes} & \lean{F42/BlockWalks/Basic.lean}\\
\cref{lem:occ-link} & \lean{scan_occ_link}, \lean{label_end_unique}, \lean{scan_occ_exact} & \lean{F42/BlockWalks/Occ.lean}\\
\cref{lem:restart} & \lean{scan_restart} & \lean{F42/BlockWalks/Restart.lean}\\
\cref{lem:cap,lem:triples} & \lean{scan_first_adv_le}, \lean{scan_tail_le}, \lean{scan_same_label}, \lean{scan_label_count_le}, \lean{scan_triples} & \lean{F42/BlockWalks/Data.lean}\\
\cref{def:loop}, \cref{lem:loop-basic} & \lean{loopWord_free4}, \lean{loop_exists_unique}, \lean{loop_triples} & \lean{F42/BlockWalks/Loop.lean}\\
\cref{lem:forced} & \lean{forced_loop} & \lean{F42/BlockWalks/Forced.lean}\\
\eqref{eq:open}, \cref{def:J}, \cref{lem:disjoint} & \lean{open_loop}, \lean{blocks_partition}, \lean{open_no_cut}, \lean{same_label_block}, \lean{block_head_first} & \lean{F42/BlockWalks/Blocks.lean}\\
\cref{lem:finite-walks} & \lean{walk_length_le}, \lean{recorded_iff}, \lean{walks_finite} & \lean{F42/BlockWalks/Automaton.lean}\\
\cref{thm:embedding} & \lean{block_embedding}, \lean{blocks_are_walks} & \lean{F42/BlockWalks/Embedding.lean}\\
\cref{cor:complete}, \cref{prop:word-path}, \cref{cor:reduction} & \lean{catalogue_complete}, \lean{word_path}, \lean{reduction} & \lean{F42/BlockWalks/WordPath.lean}\\
\cref{cor:reduction} through the stored graph & \lean{valid_transfer}, \lean{length_le_of_realizes} & \lean{F42/BlockWalks/Transfer.lean}\\
\cref{lem:loss} & \lean{loss_identity}, \lean{necessary_conditions} & \lean{Certificates.lean}\\
\cref{lem:two-cut} & \lean{two_certificate_cut} & \lean{Certificates.lean}\\
\cref{ex:unary,ex:alternating,ex:walks} & \lean{example_unary14}, \lean{example_block01}, \lean{example_queues01}, \lean{example_walk_z0} & \lean{F42/BlockWalks/Example.lean}, \lean{F42/BlockWalks/BlockExample.lean}, \lean{F42/BlockWalks/QueueExample.lean}\\
\bottomrule
\end{tabular}
\caption{The general arguments of this paper and their counterparts in
the Lean development. Names are given without their namespaces. The
comments of the Lean sources cite statements and displayed formulas by
the numbers used here.}
\label{tab:lean}
\end{table}

\begin{table}[t]
\centering
\footnotesize
\setlength{\tabcolsep}{4pt}
\begin{tabular}{@{}>{\raggedright\arraybackslash}p{0.225\textwidth}>{\raggedright\arraybackslash}p{0.40\textwidth}>{\raggedright\arraybackslash}p{0.325\textwidth}@{}}
\toprule
this paper & Lean theorems & file in \lean{Zimin/}\\
\midrule
\cref{fact:tree}: the tree & \lean{completeFull}, \lean{unavoidable29}, \lean{free28_exists}, \lean{wordsFull_nodup}, \lean{wordsFull_counts} & \lean{F42/Z3Tree/FullTree.lean}, \lean{F42/Z3Tree/CountFull.lean}\\
\cref{fact:tree}: boundary words, labels & \lean{bWords_mem}, \lean{bWords_nodup}, \lean{bWords_length}, \lean{labels_exact}, \lean{labels_length}, \lean{labels_len_bounds} & \lean{F42/LabelDictionary/Count.lean}, \lean{F42/LabelDictionary/Dictionary.lean}\\
\cref{fact:triples}: capacities & \lean{cap_bound}, \lean{cap_attained}, \lean{cap_counts}, \lean{walk_length_le_7032} & \lean{F42/BlockCatalogue/CapacityBounds.lean}, \lean{F42/BlockCatalogue/CapacityTable.lean}\\
\cref{fact:triples}: $g$, $\tail$, triples & \lean{g_greatest}, \lean{g_max}, \lean{tail_greatest}, \lean{triples_exact} & \lean{F42/LabelTables/GRange/Greatest.lean}, \lean{F42/LabelTables/TableFacts.lean}, \lean{F42/LabelTables/TailRange/Greatest.lean}, \lean{F42/LabelTables/TripleCover/ZeroExact.lean}\\
\cref{fact:loops} & \lean{dist_iff}, \lean{ret_iff}, \lean{ret_sound}, \lean{ret_complete}, \lean{loops_counts} & \lean{F42/BlockCatalogue/RetFact.lean}\\
\cref{fact:catalogue}, as a bound & \lean{catalogue_covers} & \lean{F42/BlockCatalogue/UpperBound.lean}\\
\cref{def:graph}: the stored arcs & \lean{arc_families}, \lean{family_cardinalities}, \lean{start_at}, \lean{end_at}, \lean{triple_at}, \lean{realizes_exists} & \lean{F42/LabelGraph/Correspondence.lean}, \lean{F42/BlockCatalogue/CoverTransfer.lean}\\
\cref{fact:certs}, as used in \cref{thm:upper} & \lean{dimensions}, \lean{scales}, \lean{prices_nonnegative}, \lean{mandatory_omission}, \lean{start_out}, \lean{mandatory_tail}, \lean{summary}, \lean{phi0}, \lean{phi1} & \lean{NumericalPremises.lean}, \lean{GraphCheck/Complete.lean}\\
\cref{thm:upper} & \lean{upper}, \lean{z4_free_length_le} & \lean{GraphCheck/Complete.lean}, \lean{F42/BlockCatalogue/UpperBound.lean}\\
\cref{fact:witness}, \cref{prop:lower} & \lean{witness_length}, \lean{witness_free} & \lean{F42/Lower/Witness.lean}\\
\cref{thm:main} & \lean{longest_Z4_free_binary_word}, \lean{f_4_2} & \lean{Main.lean}\\
\bottomrule
\end{tabular}
\caption{The finite facts and the main statements of this paper and their
counterparts in the Lean development. Names are given without their
namespaces.}
\label{tab:lean-finite}
\end{table}

\emph{The same data.} The Lean sources contain their own copies of the
finite data. A program of the kit (stage~6 in \cref{app:kit}) reads these
copies from the source text and compares them with the data used above.
They are identical: the $139\,834$ stored arcs agree, in endpoints,
weights and label sets, with the arcs that the first implementation
recomputes from the definitions and the catalogue (on both sides the
labels are numbered in lexicographic order); the two stored tables
and the stored set $U$ agree with the supplied files; and the word of the
formal proof is the word $w$ of \cref{fact:witness}. The formal proof is
therefore about the graph, the certificates and the word of
\cref{sec:paths,sec:upper,sec:lower}.

\emph{Size.} The development has $4\,595$ modules, the file of
definitions among them, besides the file of the final statements and the
root of the library. Most of them
are generated tables with their kernel checks: $1\,888$ modules complete
the tree of $Z_3$-free words beyond length $12$, $1\,126$ evaluate the
two tables on the arcs, $502$ establish the label data and the triples,
and $388$ the capacities, the loops and the covering of the block walks.
The general arguments from the scan onwards
(\cref{sec:chain} to \cref{sec:paths}), the criterion of
\cref{lem:spaced}, the examples and the transfer to the stored graph are
in the $19$ modules of the directory \lean{Zimin/F42/BlockWalks}, about
$4\,200$ lines. A build of the whole development from source, with one
compiler process at a time, took $27$~hours $39$~minutes on an x86-64
Linux server; its memory use peaked at $10.64$~GiB.

\subsection{A second kernel}\label{sec:kernel}
The kernel of Lean is itself a program. To guard against an error in it,
the proof was checked again by \texttt{nanoda} \cite{nanoda}, a type
checker for Lean~4 written independently in Rust. The two final theorems
and the two theorems of the development that they restate were exported
by the program \texttt{lean4export} \cite{lean4export}, with everything
on which they depend in the development, in Mathlib and in the core
library of Lean: $422\,888$ declarations. \texttt{nanoda} checked all of
them again---types, definitions, inductive types and proof terms---and
reported no type-checking error. It was configured to reject every axiom
other than the three named in \cref{sec:lean}. Its only message, issued
after the check, was that it could not print the list of axioms; the
three axioms were read from the export by the program described next.
The check ran on a single thread for $7.24$~hours, and its memory use
peaked at $2.62$~GiB. A separate program decoded the export and compared
the four exported statements and the definitions on which they depend
with a reference export, built only from the definitions and from the
statements without their proofs, and the three axioms with a reference
copy of them; they coincide.

Both kernels implement the same type theory, and the second one reads an
export produced by a Lean program. The second check therefore guards
against an implementation error in the kernel of Lean, not against a
flaw that the two checks would share.

\subsection{How the word and the tables were found}\label{sec:search}
The word was found by searches over sequences of blocks, including
large-neighbourhood and SAT-based searches guided by reduced costs;
candidate paths were converted into words, and the words were checked
for avoidance. The table $D_0$ was found by linear programming. The table
$D_*$ came from an interior-point dual solution, converted to integers
at the scale $10^8$; the aim of this second computation was a different
distribution of reduced costs at essentially the same objective value,
not a smaller bound. Intersecting
the arcs tolerated by the two tables and computing reachability produced
the set $U$. None of these procedures is part of the proof: it uses only
the resulting integer tables, the set $U$ and the word, whose required
properties are verified as described above.

\subsection{Use of AI systems}\label{sec:ai}
This work was developed through intensive use of large language models
throughout the mathematical research, the software development and the
preparation of the manuscript. OpenAI's ChatGPT~6 Astra served as the
lead model, coordinating the research programme and contributing to the
development and critical examination of the mathematical arguments, the
verification code and the manuscript. Anthropic's Claude Opus~5.5 and
Claude Fable~5.1 were used extensively in research and implementation
tasks, in computational experiments, and in the preparation and internal
review of the paper. Their use was not limited to language editing:
model-generated contributions included proposed mathematical
constructions, proof strategies, algorithms, and substantial parts of
both the search code and the verification code. The text of the present
edition was prepared by Anthropic's Claude Fable~5.2, on the basis of its
independent re-reading and rewriting of an earlier edition; the same
model wrote the third checking program of the verification kit.

The Lean development was produced in the same way, by two of these
models. ChatGPT~6 Astra wrote its first parts---the definitions, the
first general lemmas, among them those on certificates, the check of the
two tables on the stored graph and the stored table of $Z_3$-free
words---and, in the last phase,
most of the proofs of the finite facts about the numbers $g$ and
$\tail$, the triples, the loops, the capacities and the block walks, the
lower bound and the final composition. Claude Opus~5.5 wrote the proof
that the list of $Z_3$-free words is complete, the enumeration of the
boundary words and of the labels, the formal proofs of the general
arguments from the scan onwards (\cref{sec:chain} to \cref{sec:paths}),
and parts of the proofs about $g$, $\tail$ and the triples and of the
search for block walks. Each stage was
accepted only after a review of the exact statements, the axioms used,
the imported modules and the records of the build, carried out in a
session that had not written the code under review. The earliest stages
were reviewed in a separate ChatGPT session and all later ones by
ChatGPT~6 Astra: the stages written by Claude Opus~5.5 were thus reviewed
by another model, and the later stages written by ChatGPT~6 Astra by
separate sessions of the same model. ChatGPT~6 Astra also ran the long
computations of the last phase, the complete build and the check by the
second kernel. The edition of the Lean sources that accompanies
this paper, the one that was built in full and checked by the second
kernel, was produced from that development by a program that selects
the modules needed, renames modules and identifiers and revises
comments. The program was written by Claude Opus~5.5; Claude Fable~5.2
then revised its table of names and its treatment of the comments, and
ChatGPT~6 Astra reviewed the resulting names and comments. The
account of the formal proof in the present text and the program that
compares the data of the Lean sources with those of the kit were prepared
by Claude Fable~5.2.

The author selected the research goals, coordinated the model-assisted
workflow, decided which directions to pursue, and controlled external
communication. The workflow combined examination and revision of proposed
proofs with repeated execution of verification programs, negative-control
tests, and comparisons between separately written implementations; in
the formalization, a stage was accepted only after a build in which the
kernel of Lean had checked all its proofs. The author takes
responsibility for the content of the paper. Its correctness does not
rest on trust in the models: the general arguments are written out in
full above, and \cref{thm:main} is certified by the formal proof of
\cref{sec:lean}, whose statement is compared with \cref{sec:result} by
reading four definitions and two statements.

\subsection{Availability of the proof, the programs and the data}\label{sec:availability}
The repository \url{\repourl} contains, in three directories, the source
of this paper, the verification kit of \cref{app:kit} with all data
described in \cref{app:formats}, and the Lean development of
\cref{sec:lean} with the instructions for the second kernel
(\cref{app:lean}). The programs and the Lean sources are distributed
under the Apache License~2.0, and the text of the paper and the data
under the Creative Commons Attribution~4.0 licence.\archivenote

\appendix
\crefalias{section}{appendix}
\section{Specification of the finite computations}\label{app:procedures}
This appendix specifies the computations behind the finite facts, in
enough detail to be reimplemented. Labels are indexed by their rank in
lexicographic order ($0<1$, a proper prefix before its extensions); the
label of index $0$ is $0^7$.

\subsection{Tree, labels, label data and triples \texorpdfstring{\textup{(\cref{fact:tree,fact:triples})}}{}}
\begin{itemize}[leftmargin=2em]
\item \textsc{IsZ2}$(u)$: $u$ has a border of length $a$ with $1\le a$
and $2a<|u|$. \textsc{IsZ3}$(u)$: $u$ has a border of length $a$ with
$3\le a$, $2a<|u|$ and \textsc{IsZ2}$(u[1..a])$ (\cref{lem:recursive};
words of length at most $2$ are not $Z_2$-instances).
\item \textsc{Shortest}$(v)$: the shortest suffix of $v$ of length at
least $7$ satisfying \textsc{IsZ3}, or \textsc{none}.
\item \textsc{Tree}: depth-first search from $\eps$. For a word $u$
already found to be in $\cF$ and $x\in\{0,1\}$: if
\textsc{Shortest}$(ux)$ is \textsc{none}, then $ux\in\cF$ and is
explored in turn; otherwise $ux$ is a boundary word with label
\textsc{Shortest}$(ux)$. A depth guard aborts the whole run with an
error if a $Z_3$-free word of length $65$ is reached; it never truncates
the search. Output:
$\cF$, the boundary words with their labels, and $\cZ$ as the sorted set
of labels.
\item $g$ and $\Per$ directly from \cref{def:weights}; $\tail(z)$ by
propagating, from the leaves of the tree upwards, the maximal length of
a word of $\cF$ below each node, and reading the value at the node
$\fl z$; $\kap(z)$ by exhaustive search over the sets $D$ of
\cref{def:weights}.
\item $\cT$: for each boundary word $B$ and each $k$ with
$6\le k<|B|$, every label $y$ with $\fl y=B[1..k]$ contributes
$(y,\lab(B),|B|-|\lab(B)|+1)$.
\end{itemize}

\subsection{Occurrences, scans and loops \texorpdfstring{\textup{(\cref{fact:loops})}}{}}
\begin{itemize}[leftmargin=2em]
\item \textsc{Occurrences}$(V)$: all occurrences of all labels in $V$,
as triples (end, start, label), sorted by end. One implementation uses
an Aho--Corasick automaton, the others direct substring lookup; the
third also computes scans literally from \cref{def:chain}. As a
consistency check, each boundary word $B$ is required to contain exactly
one label occurrence, namely $\lab(B)$ as a suffix (\cref{lem:leaf}).
\item \textsc{Scan}$(V,p)$: repeatedly take the occurrence with the
least end among those with start at least the current restart position
$p$, record the link and its advance, and set $p$ to its start plus one,
until no such occurrence remains (\cref{lem:occ-link}(c)).
\item \textsc{Loops}: for each label $z$ and each $d\in\Dist(z)$, form
$Y=z[1..d]\,z$ and run \textsc{Scan}$(Y,2)$ with predecessor label $z$,
recording the triples (predecessor, label, advance) and stopping at the
link that starts at $d+1$. It is checked that every recorded triple is
in $\cT$, that the last link has label $z$ and ends at $|Y|$, and that
the advances sum to $d$ (\cref{lem:loop-basic}). The first two programs
first test by the criterion of \cref{lem:spaced} that $Y$ is $Z_4$-free
and would discard the pair otherwise; the third computes the types of
all factors of $Y$ and fails if one of them exceeds $3$. By
\cref{lem:loop-basic}(a) no pair is discarded, and indeed all $11\,366$
pairs yield a loop. Finally
$d\in\Ret(z)$ if and only if no recorded triple except the last leads to
$z$.
\end{itemize}

\subsection{Block walks \texorpdfstring{\textup{(\cref{fact:catalogue})}}{}}
A queued triple is represented by (target label, advance, flag); its
source is the preceding target or the current label. For every label
$x$ a depth-first search starts at $\Arr(x;();0)$. It maintains the
internal advance $\Lambda$ of the current partial walk and, for each
label, the numbers of arrivals, of final roles and of open roles, and
the sum of the distances of the open roles.
\begin{itemize}[leftmargin=2em]
\item On arrival at a label $u$ with flag $f$: abandon the partial walk
unless $f=0$ and $u$ has not been visited, or $f=1$ and $u$ has been
visited fewer than $\kap(u)$ times ((W1), (W2)).
\item Generate the roles exactly as in \cref{def:automaton}: no role at
all if a flagged triple of the queue leads to $u$; the final role if no
triple of the queue leads to $u$; the open roles for all $d\in\Ret(u)$
that pass (R2)--(R4). Skip a role whose updated counters violate (W3),
(W4) or (W5); the programs test (W5) only when $\kap(u)>2$, since it is
automatic otherwise.
\item If the departure queue is empty, record the key (entry label,
$u$, set of visited labels) with the current $\Lambda$. Otherwise remove
its first element, add its advance to $\Lambda$, and continue with an
arrival at its target with its flag.
\item On return restore all counters. Partial walks ending in the same
state are not identified. For each key keep the largest recorded
$\Lambda$.
\end{itemize}
The resulting table is compared with the supplied catalogue: the two must
have the same $55\,814$ keys and the same value for every key.

\subsection{Arcs, tables and the cut \texorpdfstring{\textup{(\cref{fact:certs})}}{}}
\begin{itemize}[leftmargin=2em]
\item Vertices are numbered $\vin t=t$ and $\vout t=3\,502+t$ for the
label of index $t$, $\START=-1$, $\END=-2$. The arcs are listed in the
order: block arcs sorted by (entry index, exit index, sorted list of
label indices); triple arcs sorted by (source index, target index,
advance); start arcs by label index; end arcs by label index. The arc
$j_0$ is the first of the list.
\item \textsc{Evaluate}$(D,Q)$: read the table; check that
$\pi^{\rm in}$, $\pi^{\rm out}$ and $\eta$ are given exactly once for
each of the $3\,502$ labels, that $\mu$ and $\nu$ are single integers,
that $\eta\ge0$ and that $Q$ is a positive integer; compute $r_j$ for
every arc by \cref{def:potential}, and $\Phi_Q(D)$.
\item \textsc{Cut}: form the set $\cA$ of affordable arcs for
$V=18\,615$; compute by graph search the set $U'$ of vertices among the
$7\,004$ vertices $\vin t,\vout t$ that are not reachable from $\START$
along arcs of $\cA$; check that the omission price of $j_0$ under $D_0$
exceeds $B_0$, that $\vin{0^7}\in U$, that no arc of $\cA$ goes from
outside the supplied set $U$ into $U$, and that $U=U'$. The numbers of
entering arcs within one budget are reported.
\end{itemize}

\subsection{The witness \texorpdfstring{\textup{(\cref{fact:witness})}}{}}
Read the first line of the file and check its length, alphabet and hash.
For each of the $18\,614$ suffixes compute the types of all its prefixes
by \cref{lem:shortborder}, maintaining the longest border and the longest
short border of the current prefix. Accept if the largest type found is
$3$ and the number of factors examined is $\binom{18\,615}{2}$. The
second check computes \textsc{Occurrences}$(w)$ and tests the distance
criterion of \cref{lem:spaced}.

\section{Data formats and exact values}\label{app:formats}
\begin{description}[leftmargin=2em,style=nextline]
\item[\texttt{w18614.txt}] First line: the word $w$ over $\{0,1\}$;
further lines begin with \texttt{\#}. The SHA-256 hash of the $18\,614$
letters, without line terminator, is
\begin{quote}\footnotesize\ttfamily
b8bb0e845c8669b9fb7e9bceb87fcd35ce3ed5c5d63f4a6fedd6086889f27404.
\end{quote}
\item[\texttt{blocks\_catalog.tsv.gz}] One line per key: entry index,
exit index, $\Lmax$, an auxiliary column, and the sorted label indices
separated by commas; $55\,814$ data lines. The proof uses the key and
$\Lmax$ only. The auxiliary column is the length (number of arrivals) of
the block walks that attain $\Lmax$ for the key; it is not the number of
labels of the key. The third program checks this description of it: for
every key, all walks attaining $\Lmax$ have the recorded length.
\item[\texttt{block\_cert\_18616.tsv.gz} ($D_0$) and \texttt{face\_ipm\_q1e8.tsv.gz} ($D_*$)]
Lines \texttt{IN $t$ $\pi^{\rm in}_t$}, \texttt{OUT $t$ $\pi^{\rm out}_t$},
\texttt{PACK $t$ $\eta_t$} for every label index $t$, and
\texttt{MU 0 $\mu$}, \texttt{NU 0 $\nu$}; comment lines begin with
\texttt{\#}. For $D_0$: $\mu=38$, $\nu=0$. For $D_*$:
$\mu=3\,800\,000\,000$, $\nu=0$, to be used with $Q=10^8$.
\item[\texttt{frame-cut.json}] The sorted list of the $2\,608$ vertex
numbers of $U$, as a JSON array.
\end{description}

\begin{center}
\begin{tabular}{@{}lr@{}}
\toprule
quantity & value\\
\midrule
$|\cF|$ (including $\eps$); greatest length & $77\,381$; $28$\\
boundary words; labels $|\cZ|$ & $77\,382$; $3\,502$\\
labels with $\kap=2,4,8$; $\max g$ & $3\,492$, $8$, $2$; $22$\\
transition triples $|\cT|$ & $77\,016$\\
pairs $(z,d)$ with $d\in\Dist(z)$; with $d\in\Ret(z)$ & $11\,366$; $11\,338$\\
block walks $|\cW|$; keys $|\cK|$; longest walk & $57\,052$; $55\,814$; $20$ arrivals\\
arcs of $G$ & $139\,834$\\
$\Phi_1(D_0)=\mu+\nu+\sum\eta+\sum_j\rn{j}$ & $18\,616=38+0+18\,006+572$\\
$\Phi_{10^8}(D_*)$ & $1\,861\,600\,000\,083$\\
budgets $B_0$, $B_*$ for $V=18\,615$ & $1$; $100\,000\,083$\\
omission price of $j_0$ under $D_0$ & $25$\\
affordable arcs $|\cA|$; $|U|$ & $50\,565$; $2\,608$\\
arcs entering $U$ & $14\,586$\\
\quad within the budget of $D_0$; of $D_*$; of both & $1\,024$; $78$; $0$\\
least excess under $D_*$ among the $1\,024$ & $100\,126\,431$\\
margin & $126\,348$\\
length of $w$; factors examined & $18\,614$; $173\,249\,805$\\
\bottomrule
\end{tabular}
\end{center}

\section{Reproducing the verification}\label{app:kit}
The repository named in \cref{sec:availability} has the directories
\texttt{paper}, \texttt{kit} (the verification kit, described here) and
\texttt{lean} (the Lean development, see \cref{app:lean}).

The finite facts are reproduced by the verification kit. Its file
\texttt{MANIFEST.json} records the SHA-256 hash of every file of the kit.
The kit requires Python~3.10 or later (standard library only) and a
C++17 compiler.
From its directory, run
\begin{verbatim}
python3 -O verify.py --output verification-run
\end{verbatim}
No network access, version-control checkout or optimisation solver is
needed. The driver checks the manifest and then runs, in order:
\begin{enumerate}[leftmargin=2em]
\item the first implementation: tree, labels, triples, loops, block
walks; comparison of the catalogue with the supplied table; evaluation
of both tables; the cut; eight negative controls;
\item the second implementation (\texttt{paper\_check.py}): the same
objects recomputed; comparison with the first on all $139\,834$ arcs, on
the reduced costs under $D_0$ and on $U$; comparison of the catalogue
with the supplied table; the witness by the distance criterion; seven
negative controls;
\item the C++ program: self-test, then all $173\,249\,805$ factors of
$w$;
\item a short program that recomputes
\cref{ex:unary,ex:alternating} by direct border tests, including the
roles and queues of all their links;
\item the third implementation (\texttt{fable\_check.py}): the tree, the
labels with their data, the triples and the loops recomputed; every loop
word checked to be $Z_4$-free; the block walks enumerated from all
$3\,502$ entry labels and the whole table compared with the supplied
catalogue; four corruptions of the catalogue, rejected in six checks;
the two examples,
including the complete table of queues of \cref{sec:queues}; the scan,
the blocks and the path of the witness; both tables and the cut; the
tests on real words described in \cref{sec:finite-facts}; and the
numbers quoted in this paper;
\item a program (\texttt{lean\_data\_check.py}) that reads the finite
data stored in the Lean sources, in the directory \texttt{lean} beside
the kit, and compares them with the arcs computed in stage~1, with the
two tables, with the set $U$ and with the word (\cref{sec:lean}). It
reads the Lean files as text and does not run Lean. The option
\texttt{-{}-without-lean} omits this stage for a copy of the kit that is
not accompanied by the Lean sources, and the verdict then says so.
\end{enumerate}
Success is reported only if every stage completes; a missing file, a
failed check or a time-out gives a non-zero exit status. No mathematical
check is expressed as an assertion that the option \texttt{-O} would
disable. The first implementation consists of programs written at
earlier stages of the project and also performs some checks unrelated to
the present proof (on an earlier, shorter word and on stored paths);
these are not hypotheses of any statement of this paper. The
documentation of the first two implementations refers to statements by
their numbers in earlier editions; \cref{tab:concordance} relates the
numbering of the statements in Version~2.3 to the present one, which is
also that of Version~2.4. (In Version~2.4 the displayed formulas
\eqref{eq:RS}, \eqref{eq:length} and \eqref{eq:open} had the numbers
$(1)$, $(2)$ and $(3)$.)

The file \texttt{NUMBERS\_MAP.md} of the kit lists the numerical
statements of this paper that are established by computation, each with
the place where it is stated, the stage that recomputes it and the field
of the output in which it appears. Besides the finite facts it covers
the descriptive figures that are not used in the proof: those of
\cref{rem:witness}, the list of the eight labels of capacity $4$ after
\cref{fact:triples}, the sentence after \cref{fact:catalogue} and the
examples in \cref{rem:ret}. Stage~5 fails if one of the values it is
responsible for differs from the value printed here. The file
\texttt{SOURCE\_MAP.md} gives the role and the hash of every input.

A complete run with Python~3.13.18 and g++~13.3.0 on x86-64 Linux took
about one minute and used less than $250$~MiB of memory.

\begin{table}[ht]
\centering
\small
\begin{tabular}{@{}lll@{}}
\toprule
content & Version~2.3 & this edition\\
\midrule
tree and labels & Finite fact~2.9 & \cref{fact:tree}\\
capacities, $\max g$; triples & Finite facts~2.12, 2.20 & \cref{fact:triples}\\
loops & Finite fact~3.4 & \cref{fact:loops}, \cref{lem:loop-basic}(a)\\
catalogue & Finite fact~3.17 & \cref{fact:catalogue}\\
certificates and cut & Finite fact~4.7 & \cref{fact:certs}\\
witness & Finite fact~5.3 & \cref{fact:witness}\\
\midrule
block embedding & Theorem~3.14 & \cref{thm:embedding}\\
word to path & Proposition~4.2 & \cref{prop:word-path}\\
loss identity; cut & Lemmas~4.5, 4.6 & \cref{lem:loss,lem:two-cut}\\
upper bound & Theorem~4.8 & \cref{thm:upper}\\
\bottomrule
\end{tabular}
\caption{Statements of Version~2.3, to which earlier documents of the
project refer, and their counterparts here.}
\label{tab:concordance}
\end{table}

\section{Building and checking the Lean proof}\label{app:lean}
The directory \texttt{lean} of the repository is a Lake project (Lake is
the build tool of Lean) for the toolchain
\texttt{leanprover/lean4:v4.19.0};
its file \texttt{lake-manifest.json} pins Mathlib at the revision
{\small\texttt{c44e0c8ee63ca166450922a373c7409c5d26b00b}}. With the
toolchain manager \texttt{elan} installed, the commands
\begin{verbatim}
lake exe cache get
lake build
lake env lean AxiomsCheck.lean
\end{verbatim}
fetch the compiled Mathlib, build the $4\,597$ modules of the development
from source and print the axioms on which the two final theorems depend.
The statements are in the files \lean{Zimin/Words.lean} and
\lean{Zimin/Main.lean}; everything else is proof. \Cref{sec:lean} gives the time and
the memory of the recorded build.

The file \texttt{INDEPENDENT\_CHECK.md} of the same directory gives the
commands for the second kernel (\cref{sec:kernel}): building
\texttt{lean4export} and \texttt{nanoda} at fixed revisions, exporting
the four theorems and running the check. The export took $49$~seconds and
the check $7.24$~hours; their memory use peaked at $2.01$~GiB and
$2.62$~GiB. The export that was checked for this paper has
$510\,620\,222$ bytes and the SHA-256 hash
\begin{quote}\footnotesize\ttfamily
\kernelexport.
\end{quote}
The export is not in the repository, and whether a repeated export is
identical to it byte for byte has not been tested.

The $4\,601$ input files of the build (the Lean sources and the three
configuration files of Lake) are identified by the hash
\begin{quote}\footnotesize\ttfamily
\leantree,
\end{quote}
which the following command prints in the directory \texttt{lean}
(the directory \texttt{.lake}, made by Lake, is left out):
\begin{verbatim}
find . -path ./.lake -prune -o -type f \( -name '*.lean' \
  -o -name lakefile.toml -o -name lake-manifest.json \
  -o -name lean-toolchain \) -print \
  | LC_ALL=C sort | xargs sha256sum | sha256sum
\end{verbatim}
The build and the check by the second kernel were made on exactly these
files.

\bibliographystyle{amsplain}
\bibliography{references}
\end{document}